\documentclass[11pt,letterpaper]{article}

\ifdefined\pdfminorversion
\fi

\usepackage[T1]{fontenc}
\usepackage{lmodern}
\usepackage[margin=1in]{geometry}
\usepackage{microtype}

\usepackage{amsmath,amsfonts}
\usepackage{graphicx}
\usepackage[tableposition=top]{caption}
\usepackage{subcaption}
\usepackage{float}
\usepackage{xcolor}
\usepackage{tikz}
\usetikzlibrary{positioning,fit,calc,shadows}
\pgfdeclarelayer{base}
\pgfdeclarelayer{bg}
\pgfdeclarelayer{fg}
\pgfsetlayers{base,bg,main,fg}

\usepackage[sort&compress,numbers]{natbib}
\usepackage[hyphens]{url}
\usepackage[hidelinks]{hyperref}
\usepackage{cleveref}
\hypersetup{
  pdftitle={Actively Learned Residual Manifold Surrogates of Coupled Multidisciplinary Systems},
  pdfauthor={Kail Yuan and Ashwin Renganathan}
}

\newcommand{\x}{\mathbf{x}}
\newcommand{\y}{\mathbf{y}}

\title{Actively Learned Residual Manifold Surrogates of Coupled Multidisciplinary Systems}
\author{%
  Kail Yuan\thanks{Ph.D. Candidate, Department of Aerospace Engineering, AIAA Student Member}
  \quad and \quad
  Ashwin Renganathan\thanks{Assistant Professor, Department of Aerospace Engineering and Institute for Computational and Data Sciences (ICDS)}\\[0.5em]
  \normalsize Computational Complex Engineered Systems Design Laboratory (CSDL)\\
  \normalsize The Pennsylvania State University\\
  \normalsize University Park, PA 16801
}
\date{November 2026}

\begin{document}

\maketitle

\begin{abstract}
    The analysis of coupled multidisciplinary systems arises frequently in engineering. Determining system-level outputs of these systems requires finding an ``equilibrium state'' in which component-level coupling variables are consistent across disciplines. This is commonly achieved using fixed-point iteration (FPI), in which disciplines are repeatedly evaluated until consistency is reached. However, the computational cost of FPI accumulates across repeated analyses and can become prohibitive when discipline evaluations are expensive. To mitigate the cost of analysis, we introduce a novel surrogate modeling approach for coupled systems that uses a multitask Gaussian process (GP) model to map combined system inputs and coupling variables to disciplinary residuals. 
    These residuals are equal to zero at equilibrium, and the intersection of all residual zero level sets represents the coupling response surface of the system, which we seek to learn.
    Drawing on established contour estimation methods, we apply an active learning strategy with an entropy-based acquisition function to efficiently improve the surrogate model of this level set. For a given system input, consistent values of the coupling variables can be obtained by finding the intersection of the residual zero level sets using only evaluations of the inexpensive surrogate model. We demonstrate empirically, using three examples, that this method yields accurate predictions across the entire input space of a coupled system. 
    Because the trained surrogate can make predictions for new, unobserved inputs without additional system evaluations, the cost of training is amortized as the number of analyses grows, resulting in substantial benefits over the state of the art.
\end{abstract}

\section{Introduction}
\label{sec:introduction}
The analysis of multidisciplinary systems arises frequently in engineering.
These systems are characterized by \textit{coupling} between the states of individual disciplines, or the mutual dependency of disciplinary states.
A classical motivating example in aeronautics is the flexible wing, which exhibits coupling between the flow solution over the wing surface and the deflection of the wing structure.
Fundamentally, most real-world engineered systems are inherently multidisciplinary; designing such systems while accounting for the underlying interdisciplinary interactions is widely known as Multidisciplinary Design Optimization (MDO)~\cite{sobieszczanski-sobieski_sensitivity_1990}.

A useful representation of a multidisciplinary system is as a \textit{coupled model}, consisting of multiple interacting subsystem models.
Interactions between disciplines are represented by a set of coupling variables passed between subsystem models as inputs and outputs.
Observing system-level outputs of a coupled model requires first finding an ``equilibrium state'' for which the coupling between disciplines is consistent and the system is physically meaningful.
Equivalently, the system can be represented in \textit{residual form} as a set of implicit equations~\cite{mdobook}. Here, a residual is the difference between the predicted and actual values of a function; solving the system is equivalent to driving the residual of each discipline to zero.
This requires solving a system of nonlinear equations, which can be challenging:
analytical solutions are rare and generally do not exist when the system includes black-box functions that provide limited information beyond their outputs. 
Examples of black-box functions include functions implemented as numerical simulation codes, such as many commonly used computational fluid dynamics (CFD) and finite element method (FEM) solvers.

In practice, solutions are typically found numerically using iterative methods~\cite{felippa2001partition}, in which the coupled disciplines are evaluated repeatedly until consistency is achieved. 
Commonly used iterative algorithms include Newton’s method and the Gauss–Seidel method, which we collectively refer to (with a slight abuse of terminology) as fixed-point iteration (FPI) methods. 
Solvers implementing these algorithms are standard in popular software packages for the analysis and optimization of coupled multidisciplinary systems, such as \mbox{OpenMDAO~\cite{Gray2019}} and GEMSEO~\cite{gemseo}.
Because the computational cost of each function evaluation accumulates with each successive iteration, the total cost of FPI can become very high when one or more of the disciplines are expensive.
The cost increases further when multiple observations of the system are required as part of an optimization loop or other outer-loop application, potentially becoming prohibitive in the long term.

A well-established approach to mitigating the computational cost of working with expensive black-box disciplines is surrogate modeling~\cite{Sacks1989experiments}.
Gaussian process (GP) regression surrogates \cite{gramacy2020surrogates, rasmussen} are preferred for this purpose because they can model a wide range of functions 
while having closed-form expressions for predictions.
Although GP surrogates require an initial computational or experimental investment to generate training observations, they can subsequently make predictions for new, unobserved inputs at substantially lower cost.

Surrogate modeling has been applied extensively to multidisciplinary coupled systems, with a particular focus on enabling MDO \cite{simpson2001kriging, Yao2012MDO, martins2013multidisciplinary}.
Broadly speaking, the current state of the art is to replace each expensive disciplinary solver with its own surrogate model, resulting in a system of coupled surrogates~\cite{dubreuil2020towards, cardoso2024constrained, berthelin2022disciplinary, Sankararaman2012satellite, kyzyurova2018gpchain, sanson2019gpchain, chiralaksanakul2007decouple, amarl2014decomposition, jakeman2022adaptive}.
A diverse range of methods falls within this paradigm~\cite{jakeman2022adaptive, asadi2024active}.
Other related surrogate approaches reduce the burden of repeated fixed-point iterations in uncertainty propagation by modeling converged coupling variables \cite{chaudhuri2018multifidelity, Hu2017mdra}, using adaptive Bayesian or Gaussian process sampling of disciplines for coupled-system uncertainty analysis \cite{ghoreishi2017adaptive,ghoreishi2021bayesian,asadi2024active}, or identifying weak couplings that can be removed with limited loss of output accuracy \citep{baptista2018optimal, Sankararaman2012satellite}.
Many of these methods may make simplifying assumptions for their surrogates, such as selective decoupling, local linearization, or Laplace approximations, at the expense of model accuracy.
Some approaches also result in surrogates that have local validity but lack global predictive utility.

In this paper, we describe (1) a novel residual surrogate modeling approach for coupled systems using a single \textit{multitask} GP model~\cite{Bonilla2007multitask,yuan2026remal,adhikary2026adaptive}, 
and (2) an efficient adaptive enrichment method for this surrogate using information entropy.
Like many existing surrogate approaches, our goal here is data efficiency: the cost of training the surrogate is amortized over many predictions, resulting in fewer evaluations of expensive disciplines overall.
The major innovation of our method is the mapping of design inputs and coupling variables to the \textit{residual} of each discipline, rather than directly to the output.
The resulting system of residuals is equivalent to the original system~\cite{mdobook} in terms of its solutions.
We then apply an active learning (AL) strategy to iteratively update the surrogate with a focus on balancing model quality and data efficiency.
Finally, the fixed point is recovered using a least-squares optimization scheme to compute intersections of the zero-residual level sets.

In contrast to existing work, our approach differs in the object being learned and in how the fixed point is recovered.
The distinction made here is not merely notational, as the residual-based surrogate directly enables our proposed calibration method.
Our primary purpose in developing this surrogate is to mitigate the computational cost of analyzing the coupled system at multiple inputs.
More specifically, because finding equilibrium states using this approach requires computing the intersections of all zero-residual contours, our objective is to accurately learn these contours using as few training observations as possible.
This problem closely resembles that of contour location (CL) in failure probability estimation~\cite{cole2023entropycontour, booth2025failure, renganathan2024efficient,renganathan2022multifidelity,renganathan2023camera,renganathan2026surrogate,booth2024actively,booth2025two,booth2025contour,booth2024hybrid}, enabling the adaptation of CL methods for efficiently training the residual-based surrogate.

The remainder of this paper is organized as follows.
Section~\ref{sec:coupled-models} introduces the residual formulation of coupled multidisciplinary systems and characterizes their equilibrium solution manifold.
Section~\ref{sec:gp} presents the multitask GP surrogate, entropy-based active learning, and fixed-point recovery procedure.
Section~\ref{section:numerical-experiments} presents results for the satellite, aerostructures, and turbine examples, including comparisons with conventional surrogates and an ablation study of cross-task covariance.
Section~\ref{sec:conclusions} summarizes the findings and discusses the method's limitations.
Appendices~\ref{appendix:turbine-equations} and~\ref{appendix:experiment-constants} provide the turbine residual equations and additional specifications for the numerical experiments, respectively.

\section{Coupled multidisciplinary systems}
\label{sec:coupled-models}

Consider a generic coupled system with $m$ disciplines.
A coupled model for this system can be written as
\begin{equation}
    \begin{alignedat}{2}
        y_i =& f_i \left( \x, \y_{-i} \right),~ \forall i \in [m] \qquad &\text{(state)} \\
        z =& g \left( \x, \y^\star \right) \qquad &\text{(output)}
        \label{eqn:md_system}
    \end{alignedat}
\end{equation}
Here, $\x \in \mathcal{X} \subseteq \mathbb{R}^d$ is the design vector, $y_i \in \mathcal{Y}_i \subseteq \mathbb{R}^{o_i}$ is the ``coupling'' variable output of discipline $i$, and $z \in \mathbb{R}$ is the system-level output.
We use the shorthand notation:
\[
    \mathbf{y} := (y_1,\ldots,y_m),
    \qquad
    \mathbf{y}_{-i} := (y_1,\ldots,y_{i-1},y_{i+1},\ldots,y_m).
\]

The superscript $(\cdot)^\star$ denotes an equilibrium quantity. For each discipline \(i\in[m]\),
\(f_i\)
maps the design variables \(\x\) and the other coupling variables \(\y_{-i}\) to the coupling variable output \(y_i\). 
The consistency condition at equilibrium is thus
\begin{equation}
    \|y_i^\star - f_i(\x, \y_{-i}^\star)\| = 0,~\forall i\in[m]
    \label{eq:condition}
\end{equation}

\subsection{Residual form of the coupled model}
\label{subsec:residuals}
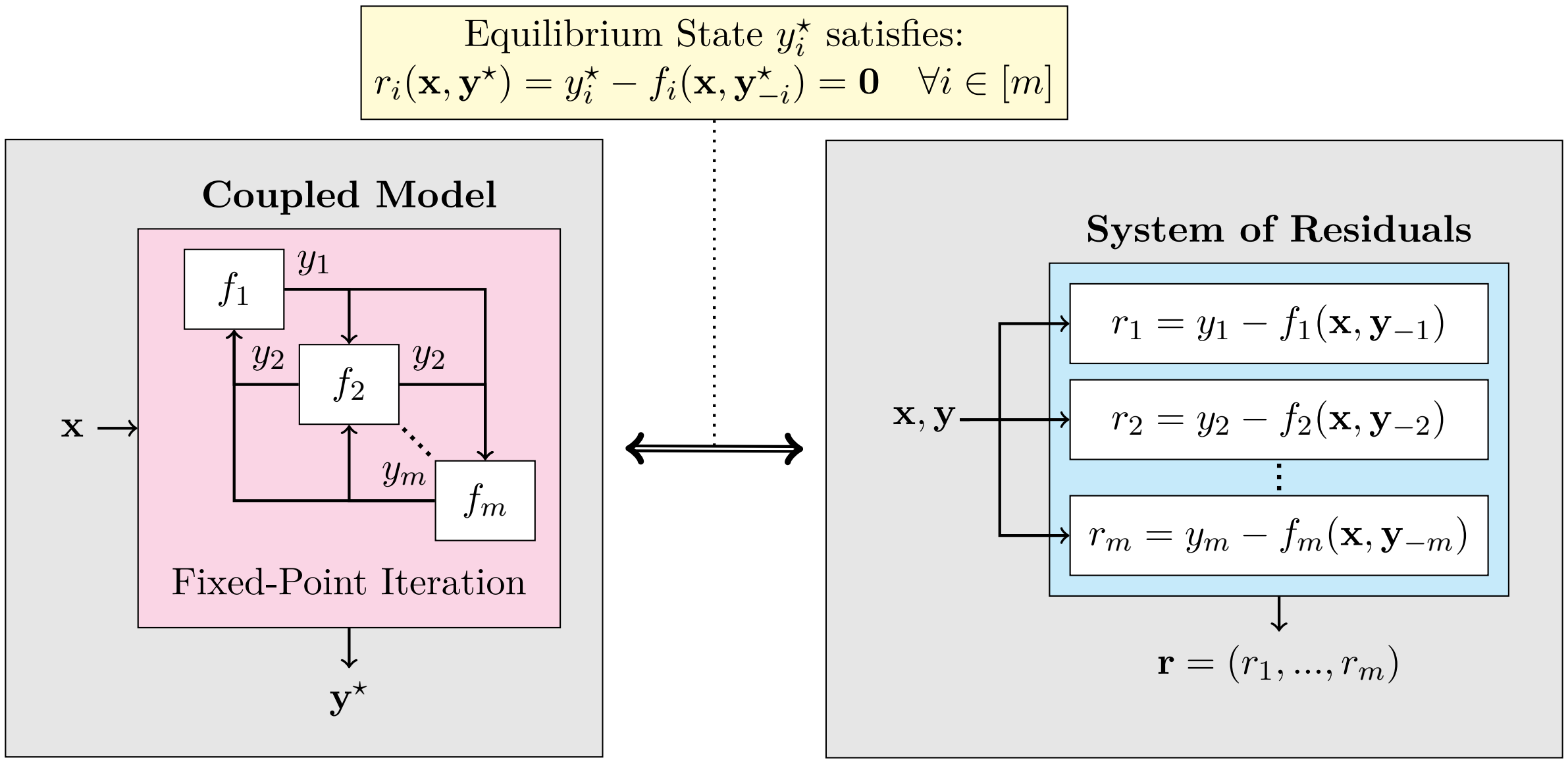
\begin{figure}[htb!]
    \centering
    \begin{tikzpicture}[
        node distance=1.8cm,
        block/.style={rectangle, draw, minimum width=1.0cm, minimum height=0.8cm, fill=white},
        thickarrow/.style={->, thick},
        thickarrow_rev/.style={<-, thick}
    ]

        \node[block] (f1) at (0,0) {$f_1$};
        \node[block, below right=0.2cm of f1] (f2) {$f_2$};
        \node[block, below right=0.5cm of f2] (fm) {$f_m$};

        \draw[thickarrow] (f1.east) -- +(0.3,0) node[above] {$y_1$} -| (f2.north);
        \draw[thickarrow] (f2.east) -- +(0.3,0) node[above] {$y_2$} -| (fm.north);
        \draw[thickarrow] (f1.east) -| (fm.north);
        \draw[thickarrow] (f2.west) -- +(-0.3,0) node[above] {$y_2$} -| (f1.south);
        \draw[thickarrow] (fm.west) -- +(-0.3,0) node[above] {$y_m$} -| (f2.south);
        \draw[thickarrow] (fm.west)  -| (f1.south);

        \draw[dotted, very thick] ($(f2.south east)!0.1!(fm.north west)$) -- ($(f2.south east)!0.9!(fm.north west)$);

        \node[below=1.3cm of f2] (fpi) {Fixed-Point Iteration};

        \begin{pgfonlayer}{bg}
            \node[fit=(f1)(f2)(fm)(fpi), fill=magenta!20, inner sep=0.2cm, draw] (coupled system box) {};
        \end{pgfonlayer}
        \node[above=0cm of coupled system box] (coupled system box label) {\textbf{Coupled Model}};

        \node[left=0.4cm of coupled system box] (Xn) {$\mathbf{x}$};
        \draw[thickarrow] (Xn.east) -- (coupled system box.west);

        \node[below=0.4cm of coupled system box] (yn) {$\y^\star$};
        \draw[thickarrow] (coupled system box.south) -- (yn.north);
        
        \begin{pgfonlayer}{base}
            \node[fit=(Xn)(yn)(coupled system box)(coupled system box label), fill=black!10, minimum height=6.2cm, minimum width=6cm, draw] (coupled system canvas) {};
        \end{pgfonlayer}

        \node[block, minimum width=4.2cm] at (10.5, -0.345) (r1) {$r_1=y_1-f_1(\mathbf{x}, \y_{-1})$};
        \node[block, below=0.15cm of r1, minimum width=4.2cm] (r2) {$r_2=y_2-f_2(\mathbf{x}, \y_{-2})$};
        \node[block, below=0.35cm of r2, minimum width=4.2cm] (rm) {$r_m=y_m-f_m(\mathbf{x}, \y_{-m})$};

        \draw[dotted, very thick] ($(r2.south)!0.1!(rm.north)$) -- ($(r2.south)!0.9!(rm.north)$);

        \begin{pgfonlayer}{bg}
            \node[fit=(r1)(rm), fill=cyan!20, inner sep=0.2cm, draw] (decoupled system box) {};
        \end{pgfonlayer}
        \node[above=0cm of decoupled system box] (decoupled system box label) {\textbf{System of Residuals}};

        \node[left=1cm of r2] (Zn) {$\mathbf{x}, \y$};
        \coordinate[right=0.3cm of Zn.east] (arrow root);
        \draw[thickarrow] (arrow root) |- (r1.west);
        \draw[thickarrow] (Zn.east) -- +(-0.1,0) -- (r2.west);
        \draw[thickarrow] (arrow root) |- (rm.west);

        \node[below=0.35cm of decoupled system box] (rn) {$\mathbf{r}=(r_1,...,r_m)$};

        \draw[thickarrow] (decoupled system box.south) -- (rn.north);

       \begin{pgfonlayer}{base}
            \node[fit=(Zn)(rn)(decoupled system box)(decoupled system box label), fill=black!10, minimum height=6.2cm, minimum width=7.4cm, draw] (decoupled system canvas) {};
        \end{pgfonlayer}

        \draw[<->, double, thick] ($(coupled system canvas.east)!0.1!(decoupled system canvas.west)$) -- ($(coupled system canvas.east)!0.9!(decoupled system canvas.west)$);

        \coordinate (connector) at ($(coupled system canvas.east)!0.5!(decoupled system canvas.west)$);
        
        \node[block, above=3.3cm of connector, align=center, fill=yellow!20, draw] (eq state) {Equilibrium State $y_i^\star$ satisfies: \\ $r_i(\x,\y^\star)=y^\star_i-f_i(\x,\y^\star_{-i})=\mathbf{0} \quad \forall i \in [m]$};

        \draw[dotted, thick] (eq state.south) -- (connector);
    \end{tikzpicture}
    \caption{Conversion of a typical coupled model representation to a system of independent residuals.}
    \label{fig:coupled-decoupled-models}
\end{figure}

We define the disciplinary residual
\begin{equation}
    r_i(\x,\y):=y_i-f_i(\x,\y_{-i})
    \label{eq:residual}
\end{equation}
At equilibrium, the consistency condition in Eq.~\ref{eq:condition} becomes
\begin{equation}
    \|r_i(\x,\y^\star)\|=0,~\forall i \in [m].
    \label{eq:residual-condition}
\end{equation}
This is exactly equivalent to Eq.~\ref{eq:condition}. For a fixed design input \(\x\), the original coupled equations are satisfied if and only if Eq.~\ref{eq:residual-condition} holds. Thus, the original coupled system and the residual system have the same equilibrium solutions.
Unlike conventional FPI, which treats the coupling variables as internal states, we treat the coupling variables as independent inputs when evaluating each discipline in this residual formulation.
This decouples the disciplinary evaluations. Note that no coupling input is removed from any discipline, so this is not a simplifying assumption.
The equivalence between the original coupled model and the system of decoupled residuals is illustrated in Fig.~\ref{fig:coupled-decoupled-models}.

\subsection{Manifold representation of the equilibrium solution set}
\label{sec:manifold}
Using the notation defined in Section~\ref{sec:coupled-models}, the ambient space \(\mathcal{A}\) of our surrogate is
\[
    \mathcal{A}
    = \mathcal{X} \times \prod_{i=1}^{m} \mathcal{Y}_i
    \subseteq
    \mathbb{R}^{d} \times \prod_{i=1}^{m} \mathbb{R}^{o_i}
    \qquad
    \dim(\mathcal{A}) = d + \sum_{i=1}^m o_i.
\]
Assume the disciplinary functions $f_i$ are smooth on the relevant domain. 
For each coupling residual \(r_i\),
we define the equilibrium level set \(M_0^i\) as
\[ 
    M_0^i := r_i^{-1}(0). 
\] 
This set consists of all points \((\x,\y)\) at which \(\|r_i(\x,\y)\|=0\) such that discipline \(i\) is consistent. Since 
\[ 
    \frac{\partial r_i}{\partial y_i} = I_{o_i}, 
\] 
the Jacobian $Dr_i$ contains an $o_i\times o_i$ identity block and therefore has full row rank $o_i$ everywhere. In the special scalar case $o_i=1$, this partial derivative equals 1 and the Jacobian is therefore nonzero. Therefore, $0$ is a regular value of $r_i$. 
By the regular value theorem~\cite{guillemin2010differential}, the level set $M_0^i$ is a smooth embedded submanifold of codimension $o_i$ in $\mathcal{A}$.

We then define the combined residual map $\mathbf{r} := (r_1,\ldots,r_m)$ and the solution set
\[
    S := \bigcap_{i=1}^m M_0^i = \mathbf{r}^{-1}(0).
\]
The solution set $S$ consists of all design--equilibrium pairs $(\x,\y^\star)$ for which every discipline is consistent and which are thus solutions to the coupled system. 
Accordingly, accurately learning the zero level sets $M_0^i$ is critical to obtaining accurate solutions of the system. A given design input may correspond to zero, one, or multiple equilibrium points.

\subsection{Equilibrium solution manifold and interpretation}
\label{subsec:solution-manifold}
At any point $p\in S$ where $D\mathbf{r}(p)$ has full row rank $\sum_{i=1}^m o_i$, the intersection is locally transverse (equivalently, the family of residual zero-level sets is collectively transverse at $p$). By the regular value theorem~\cite{guillemin2010differential}, $S$ is also a smooth embedded submanifold of $\mathcal{A}$ in a neighborhood of $p$.
The set of such points,
\[
    S_{\mathrm{reg}}:=\left\{p\in S:\operatorname{rank}D\mathbf{r}(p)=\sum_{i=1}^m o_i\right\},
\]
is the regular part of the solution set. 
If nonempty, $S_{\mathrm{reg}}$ is a smooth embedded submanifold of $\mathcal{A}$, which we refer to as the \textit{solution manifold}. Its codimension and dimension are
\[
    \mathrm{codim}_{\mathcal{A}}(S_{\mathrm{reg}}) = \sum_{i=1}^m o_i,
    \qquad
    \dim(S_{\mathrm{reg}}) = \dim(\mathcal{A}) - \mathrm{codim}_{\mathcal{A}}(S_{\mathrm{reg}}) = d.
\]
Thus, the regular solution manifold has the same dimension as the design space \(\mathcal{X}\). 
This is the same set of points that response surface methods target, though such surrogates are typically restricted to a single solution branch at a time.
At points where the rank condition fails, $S$ may fail to be a manifold, for example, at critical points where distinct solution branches meet.
Note that these critical points may still be equilibria; the rank condition need not hold at every equilibrium point, nor does it guarantee that the solution set is nonempty.

\section{Surrogate modeling}
\label{sec:gp}

Gaussian process (GP) regression provides a probabilistic surrogate for an unknown scalar function~\cite{rasmussen,gramacy2020surrogates,renganathan2026qpots}, and has been widely applied to a variety of engineering problems including design optimization~\cite{bachman2026bayesian,carlson2025multiobjective,renganathan2023qpots,renganathan2026learning,plaban2026derivative,renganathan2021lookahead}, uncertainty quantification~\cite{davis2026bayesian,davis2026uncertainty}, and contour location~\cite{booth2025contour,renganathan2023camera}. 
In the context of this work, we train a GP surrogate to map inputs to coupling residuals (see Eq.~\ref{eq:residual}) rather than directly to discipline outputs. 
Let
\[
    \mathbf{u} = \left(\x,\y\right)
    \in
    \mathcal{X}\times \prod_{i=1}^m \mathcal{Y}_i
    = \mathcal{U}
\]
denote the augmented input, which contains both design variables and
exogenous coupling variables.
An independent GP model places a separate prior on each disciplinary residual:
\[
    r_i(\mathbf{u})
    \sim
    \mathcal{GP}\!\left(
        \mu_i(\mathbf{u}),
        k_i(\mathbf{u},\mathbf{u}';\boldsymbol{\theta}_i)
    \right),
\]
where \(\mu_i\) is the mean function and \(k_i\) is a covariance kernel
with hyperparameters \(\boldsymbol{\theta}_i\).
Given $N$ residual observations
\(
    \mathbf{R}_i
    =
    [r_{i,1},\ldots,r_{i,N}]^T
\)
at augmented inputs
\(
    \mathbf{U}
    =
    [\mathbf{u}_1,\ldots,\mathbf{u}_N]^T,
\)
where \(r_{i,n}=r_i(\mathbf{u}_n)\), the training covariance matrix is
\[
    \mathbf{K}_{y,i}
    =
    \mathbf{K}_i + \sigma_{n,i}^2\mathbf{I},
    \qquad
    (\mathbf{K}_i)_{nn'}
    =
    k_i(\mathbf{u}_n,\mathbf{u}_{n'};\boldsymbol{\theta}_i),
\]
where \(\sigma_{n,i}^2\) is the observation-noise variance.
For a new point \(\mathbf{u}_*\), the posterior distribution of the
latent residual \(r_i(\mathbf{u}_*)\), conditional on the training data
\(\mathcal{D}_i\), 
is Gaussian:
\[
    r_i(\mathbf{u}_*) \mid \mathcal{D}_i
    \sim
    \mathcal{N}\!\left(
        \widehat{\mu}_i(\mathbf{u}_*),
        \widehat{\sigma}_i^2(\mathbf{u}_*)
    \right),
\]
with mean and variance
\[
    \widehat{\mu}_i(\mathbf{u}_*)
    =
    \mu_i(\mathbf{u}_*)
    +
    \mathbf{k}_{i,*}^T
    \mathbf{K}_{y,i}^{-1}
    (\mathbf{R}_i-\mathbf{M}_i),
    \qquad
    \widehat{\sigma}_i^2(\mathbf{u}_*)
    =
    k_i(\mathbf{u}_*,\mathbf{u}_*)
    -
    \mathbf{k}_{i,*}^T
    \mathbf{K}_{y,i}^{-1}
    \mathbf{k}_{i,*},
\]
where
\[
    \mathbf{k}_{i,*}
    =
    [k_i(\mathbf{u}_1,\mathbf{u}_*),\ldots,
      k_i(\mathbf{u}_N,\mathbf{u}_*)]^T,
    \qquad
    \mathbf{M}_i
    =
    [\mu_i(\mathbf{u}_1),\ldots,\mu_i(\mathbf{u}_N)]^T.
\]
The circumflex \(\widehat{(\cdot)}\) denotes a posterior predictive quantity.
The kernel lengthscales, process variance, mean-function parameters, and observation-noise variance are typically inferred by maximizing the marginal likelihood~\cite{rasmussen}.
Although this independent construction is straightforward, it treats each residual separately and therefore cannot exploit correlations between residual components.
To address this limitation, we use a \textit{multitask} GP model, which is discussed next.

\subsection{Multitask Gaussian process surrogates}
\label{subsec:mtgp}
A multitask Gaussian process (MTGP)~\cite{Bonilla2007multitask} model extends the single-output GP model by placing a joint prior on multiple correlated outputs, or ``tasks.'' 
Applying this to the coupled model, we treat each disciplinary residual as a task; these tasks are modeled jointly using the intrinsic coregionalization model (ICM)~\cite{Bonilla2007multitask, alvarez2012kernels}.
This allows observations of one residual component to inform predictions of another via learned cross-residual covariance.
Under this model, the stacked residual
\(
    \mathbf{r}(\mathbf{u})
    =
    \left(
        r_1(\mathbf{u}),\ldots,r_m(\mathbf{u})
    \right)
\)
has the joint prior
\[
    \mathbf{r}(\mathbf{u})
    \sim
    \mathcal{MTGP}
    \left(
        \boldsymbol{\mu}(\mathbf{u}),
        \mathbf{K}\big((\mathbf{u},i),(\mathbf{u}',j)\big)
    \right),
\]
with the covariance between two points and two tasks given by
\[
\mathbf{K}\left( (\mathbf{u},i),(\mathbf{u}^\prime,j) \right)
=\operatorname{Cov}\!\left(r_i(\mathbf{u}),r_j(\mathbf{u}')\right)
=k_\mathcal{U}(\mathbf{u},\mathbf{u}^\prime; \theta_{\mathcal{U}}) B_{ij}
\]
Here, \(k_{\mathcal{U}}\) is a radial basis function (RBF)~\cite{rasmussen} kernel over the augmented input space and
\(\mathbf{B}\in\mathbb{R}^{m\times m}\) is a positive semidefinite
coregionalization matrix. Note that this requires all tasks to have the same input domain, and task training targets are still limited to scalar values. The input kernel describes correlation between residual
evaluations at different design--coupling states, while \(\mathbf{B}\) describes correlations between tasks. Its diagonal entries describe per-task residual variances, and its off-diagonal entries encode cross-task (cross-residual) covariances.
The independent GP model is recovered as the special case in which \(\mathbf{B}\) is diagonal.

The covariance is computed for every pair of observations across all tasks to obtain the full covariance matrix.
Let $\mathcal{D}=\{(\mathbf{u}_a, \tau_a)\}_{a=1}^{Q}$ be the set of all observations, where $\mathbf{u}_a \in \mathcal{U}$ is the input for observation $a$ and $\tau_a \in [m]$ is a task label, required for computing the cross-task covariance matrix. Task $i$ has $n_i$ observations, with $\sum_{i=1}^{m} n_i = Q$. Let $K_{\mathcal{U}}$ be the $Q \times Q$ input-kernel matrix with entries
\[
\big[K_{\mathcal{U}}\big]_{ab} = k_{\mathcal{U}}(\mathbf{u}_a, \mathbf{u}_b; \boldsymbol{\theta}_{\mathcal{U}}),
\]
and let $B_{\boldsymbol{\tau}\boldsymbol{\tau}}$ be the $Q \times Q$ task-covariance matrix with entries
\[
\big[B_{\boldsymbol{\tau}\boldsymbol{\tau}}\big]_{ab} = B_{\tau_a \tau_b}.
\]
The covariance matrix of the stacked residuals at the observed points is then
\[
\mathbf{K} = K_{\mathcal{U}} \odot B_{\boldsymbol{\tau}\boldsymbol{\tau}}
\]
where $\odot$ is the elementwise (Hadamard) product.
Entry $(a,b)$ of $\mathbf{K}$ equals
\[
\operatorname{Cov}\big(r_{\tau_a}(\mathbf{u}_a), r_{\tau_b}(\mathbf{u}_b)\big) = k_{\mathcal{U}}(\mathbf{u}_a,\mathbf{u}_b;\boldsymbol{\theta}_{\mathcal{U}})\,B_{\tau_a\tau_b}.
\]
The matrix $B_{\boldsymbol{\tau}\boldsymbol{\tau}}$ is formed by indexing the $m \times m$ task matrix $B$ with the task labels, so it has repeated rows and columns whenever several observations share a task.
Computing the covariance matrix using the Hadamard product is less computationally efficient than using the Kronecker product~\cite{Bonilla2007multitask}. However, the Kronecker product requires every task to be observed at every input, which is detrimental when observations are expensive, as it requires additional evaluations to fill out the grid. ``Hadamard'' MTGP regression does not have this requirement, allowing more flexibility in training data selection.

The posterior mean gives the surrogate residual equations used to approximate
the multidisciplinary fixed point,
\[
    \widehat{\boldsymbol{\mu}}
    \left(
        \mathbf{u}
    \right)
    =
    \mathbf{0},
\]
while the posterior covariance quantifies uncertainty in the residual vector and
retains the learned cross-residual dependencies. Thus, unlike independent GP
models, the MTGP represents the residual equilibrium manifold jointly across all
coupling residuals.

\subsection{Active learning}
\label{sec:entropy-active-learning}
We apply active learning to the multitask residual surrogate by using an acquisition function to select new points to add to the training set.
Active learning uses a heuristic to select new observations and adaptively update a surrogate model in a data-efficient manner.
For each task, we iteratively select new points by maximizing some \textit{acquisition function} $\alpha$:
\[
    \widetilde{\mathbf{u}}_i \in \operatorname*{arg\,max}_{\mathbf{u}\in\mathcal{U}} \alpha_{i,\mathcal{D}}(\mathbf{u}), \qquad i \in [m].
\]
Each active-learning iteration acquires $m$ new observations (one per task).
The goal of our method is to obtain an accurate model with as few evaluations as possible.
To maximally reduce model uncertainty at every step, we select an acquisition function derived from \textit{entropy}~\cite{Hennig2011}, a measure of uncertainty in a random variable. This is described in the following subsection.

Although the underlying surrogate models the residuals jointly through the shared coregionalization structure of the multitask GP, this acquisition strategy treats the $m$ acquisitions as independent searches for each task and does not account for how resolving uncertainty in one residual affects the predicted zero-contour intersection.

\subsubsection{Contour entropy}
To reduce uncertainty about each equilibrium manifold modeled by the surrogate, we employ an entropy-based acquisition function that greedily selects points where model uncertainty is highest~\cite{Hennig2011, marques2018contourentropy}.
This strategy is adapted from contour location (CL)~\cite{cole2023entropycontour,booth2025failure}; specifically, we follow the formulation of contour entropy by Cole et al.~\cite{cole2023entropycontour}. 
For each task $i$ of a multitask GP conditioned on observation set $\mathcal{D}$, the entropy $H_{i,\mathcal{D}}$ at input $(\x,\y)$ is given by
\begin{equation}
    \begin{gathered}
        z_{i,\mathcal{D}}(\x,\y)
        = \frac{\widehat{\mu}_{i,\mathcal{D}}(\x,\y)-T}
               {\widehat{\sigma}_{i,\mathcal{D}}(\x,\y)} \\
        H_{i,\mathcal{D}}(z_{i,\mathcal{D}})
        = -\Bigl[\Phi(z_{i,\mathcal{D}})
            \log\!\left(\Phi(z_{i,\mathcal{D}})\right)\Bigr]
          - \Bigl[\left(1-\Phi(z_{i,\mathcal{D}})\right)
            \log\!\left(1-\Phi(z_{i,\mathcal{D}})\right)\Bigr]
    \end{gathered}
    \label{eq:entropy}
\end{equation}
where \(\Phi(\cdot)\) is the standard Gaussian CDF, \(\widehat{\mu}_{i,\mathcal{D}}(\x,\y)\) and 
\(\widehat{\sigma}_{i,\mathcal{D}}(\x,\y)\) are the \(i\)-th marginal posterior mean and standard deviation, respectively, and $T$ is a scalar threshold value.
In practice, the CDF is clipped away from 0 and 1 to avoid numerical issues in the logarithms.
For an input \((\x,\y)\), entropy quantifies surrogate uncertainty about whether the residual \(r_i(\x,\y)\) is above or below the threshold $T$. 
Entropy is large when the quantity \(z_{i,\mathcal{D}}\) is close to zero, which occurs when \(\widehat{\mu}_{i,\mathcal{D}}(\x,\y)\) is close to the threshold $T$, or when the posterior standard deviation \(\widehat{\sigma}_{i,\mathcal{D}}\) is high; it attains a global maximum when the mean crosses the threshold.
Since we are interested in learning the residual zero level sets $M_0^i$, we choose $T=0$, resulting in high entropy near the predicted zero level set and ultimately promoting exploration nearby.

\subsection{Residual manifold surrogates}
\begin{figure}[htb!]
\centering\begin{tikzpicture}[node distance=1.8cm,block/.style={rectangle, draw, minimum width=1.0cm, minimum height=0.8cm, fill=white},thickarrow/.style={->, very thick},thickarrow_rev/.style={<-, very thick}]

% Decoupled model
\node[double copy shadow, fill=white, draw] (model) at (0,0) {$r_i \left(\mathbf{x},\y \right)$};
\node[above=0.2cm of model, align=center] (model label) {\scriptsize Decoupled Model};
\begin{pgfonlayer}{bg}
    \node[fit=(model)(model label), fill=cyan!20, inner sep = 0.3cm, draw] (model box) {};
\end{pgfonlayer}

% Input
\node[block, above=1.4cm of model, align=center] (Zn0) 
{
    $X_{n_0}$\\
    $\left\{ {Y}_{i,n_0} \right\}_{i=1}^m$
};
\node[right=0cm of Zn0, align=center] {\textbf{Initial}\\\textbf{Training}};
\draw[thickarrow] (Zn0.south) -- (model box.north);

% GP
\node[block, fill=yellow!70, right=2.5cm of model, align=center] (gp) {Train MTGP\\Surrogate $\mathcal{G}_n$};
\draw[thickarrow] (model.east) -- 
    +(0.5,0) node[anchor=south west, align=center] (decoupled model output) {$X_n$\\$\{Y_{i,n}\}_{i=1}^m$} --
    (gp.west);
\node[below=0cm of decoupled model output, align=center] {$\{R_{i,n}\}_{i=1}^m$};
\node[right=0cm of gp.east, anchor=south west] {$\mathcal{G}_n$};

% Entropy
\node[block, below right=0.9cm and 0.5cm of gp.south east, anchor=north east, align=center, label=above:Active Learning] (entropy) {
    Acquire new $\mathbf{x}_{n+1}, \y_{n+1}$\\
    using entropy:\\[0.4cm]
    $
        \begin{aligned}
            \underset
                {
                    \mathbf{x} \in \mathcal{X},~ y_i \in \mathcal{Y},~\forall i \in [m]
                }
                {
                    \mathrm{argmax}
                }
            \: H\left((\mathbf{x}, \y) \; | \; \mathcal{D}_n\right) \\
        \end{aligned}
    $
};
\draw[thickarrow] (entropy.west) -| (model box.south);
\node[below right=0cm and 0.1cm of entropy.west, anchor=north east, align=center] (out label) 
{
    $X_{n+1}$\\
    $\left\{ {Y}_{i, n+1} \right\}_{i=1}^m$\\
};
\node[above=1.0cm of out label.north, anchor=center] {\scriptsize $n \gets n+1$};

\coordinate[right=1cm of gp] (gp else);

\begin{pgfonlayer}{base}
    \node[fit=(model box)(entropy)(gp else)(Zn0), fill=black!9, draw] (training canvas) {};
    \node[anchor=north east, inner sep=0.2cm] at (training canvas.north east) (training label) {\large \textbf{TRAINING}};
\end{pgfonlayer}

% Notation
\node[block, above=0.2cm of training canvas.north west, anchor=south west, align=center] (notation) 
{
% Batching: 
$
    X_n = 
    \begin{bmatrix}  
        \mathbf{x}_1^T \\
        \mathbf{x}_2^T \\
        \vdots \\
        \mathbf{x}_n^T
    \end{bmatrix}
    \quad
$
$    
    Y_n = 
    \begin{bmatrix}  
        \y_1^T \\
        \y_2^T \\
        \vdots \\
        \y_n^T
    \end{bmatrix}
    \quad
$
$
    R_{i, n} = 
    \begin{bmatrix}  
        r_{i,1}^T \\
        r_{i,2}^T \\
        \vdots \\
        r_{i,n}^T
    \end{bmatrix}
$};

% Prediction
\node[block, above right=1.5cm and 1cm of entropy.south east, anchor=south west, align=center] (sse) 
{
    Minimize SSE: \\[0.2cm]
    $
        \begin{aligned}
            \underset
                {
                    y_i \in \mathbb{R}^{o_i},~\forall i \in [m]
                }
                {
                    \mathrm{argmin}
                }
            \frac{1}{2} \sum_{i=1}^{m} \hat{r}_i^2(\y; \mathbf{x}) \\
        \end{aligned}
    $
};
\draw[thickarrow] (gp.east) -- +(2.7,0) node[above] {\scriptsize if training is complete} -| (sse.north);
\draw[thickarrow] (gp else) -- +(0,-0.4) node[left] {\scriptsize else} |- (entropy.east);

\node[block, above=1cm of $(sse.north)!0.5!(sse.north east)$, label=above:Input] (xdesign) {$\mathbf{x}$};
\draw[thickarrow] (xdesign.south) -- ($(sse.north)!0.5!(sse.north east)$);

\coordinate[below right=0.15cm and 0.7cm of training label.north east] (prediction corner);

% Output
\node[block, below=0.49cm of $(sse.south)!0.5!(sse.south east)$, anchor=north] (output) {$\y$};
\coordinate[below=0.2cm of output] (prediction bottom);
\draw[thickarrow] ($(sse.south)!0.5!(sse.south east)$) -- (output.north);
\node[left=0cm of output, align=center] {\textbf{Predicted}\\\textbf{Fixed Point}};

\begin{pgfonlayer}{base}
    \node[fit=(sse)(xdesign)(prediction bottom)(prediction corner), fill=black!9, draw] (prediction canvas) {};
    \node[anchor=north east, inner sep=0.2cm] at (prediction canvas.north east) (prediction label) {\large \textbf{PREDICTION}};
\end{pgfonlayer}

\coordinate[right=0.2cm of notation.north east] (ul);
\coordinate[above=0.2cm of prediction canvas.north east] (lr);
\node[block, fit=(ul)(lr), inner sep=0cm, align=center, fill=yellow!20] (openmdao2) 
    {
        \vspace*{0cm}\\
        Prediction validated\\
        against ``truth'' from\\
        \includegraphics[width=4cm]{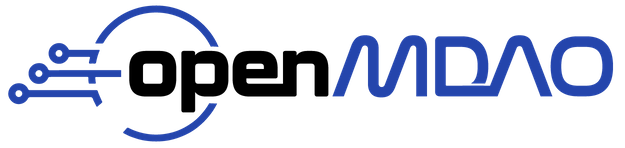}
    };

\end{tikzpicture}
\caption{Overview of the residual surrogate method. Here, $\mathcal{D}_n$ denotes the current training data.}
\label{fig:block-diagram}

\end{figure}
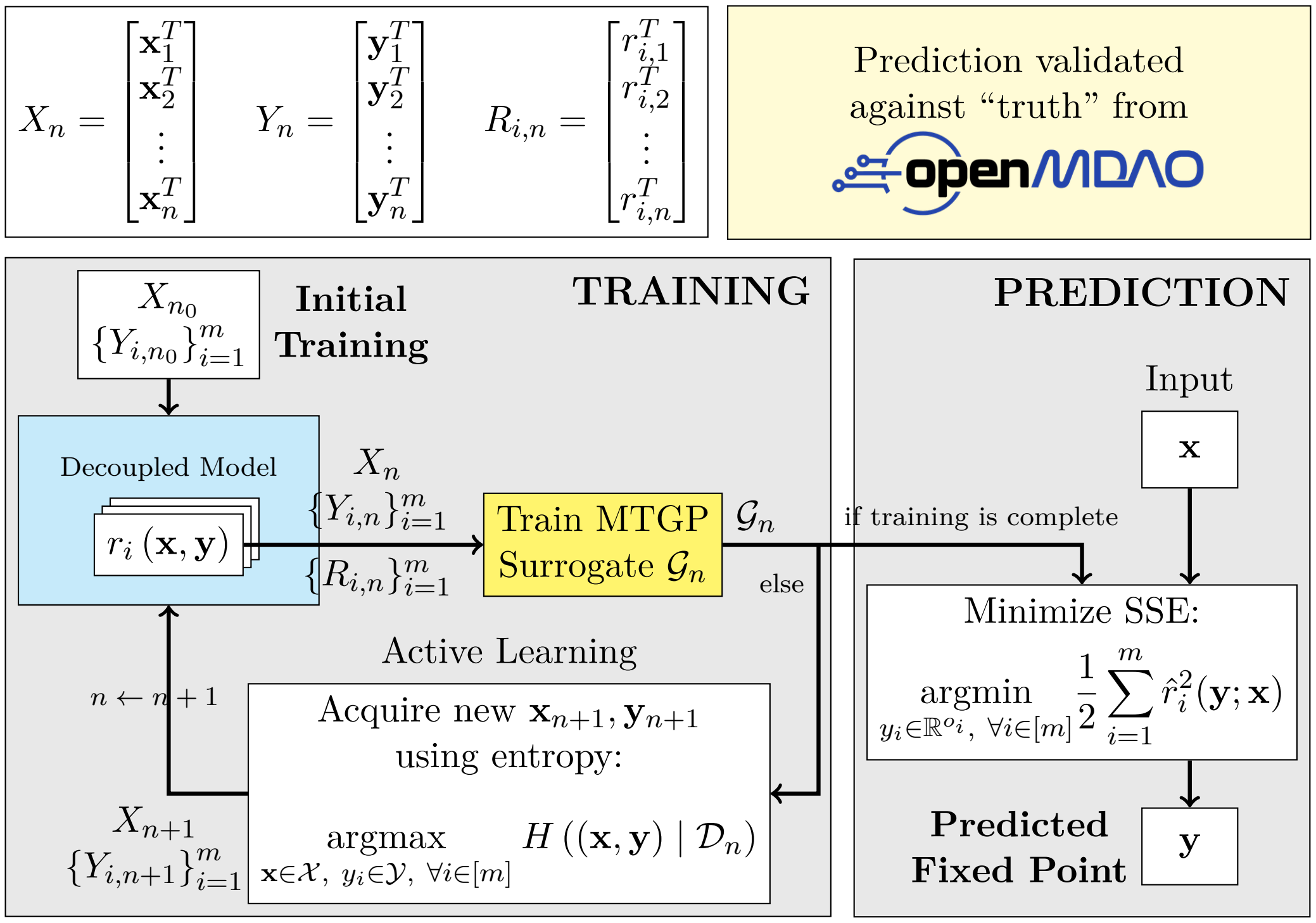

With the necessary background established, we now describe the construction and use of a residual manifold surrogate.
The approach consists of three steps:
generation of residual observations,
training of an MTGP surrogate (including both initial training and active learning), and 
fixed-point recovery from the trained surrogate.
The full process of training a residual manifold surrogate is illustrated in Fig.~\ref{fig:block-diagram}.

\subsubsection{Residual training data generation}
Training data are generated by evaluating the disciplines in residual form.  At a candidate augmented input
\(\mathbf{u}_c=(\mathbf{x}_c,\mathbf{y}_c)\), 
the coupling variables
\(\mathbf{y}_c\) 
are supplied as independent inputs to each discipline rather than being obtained through fixed-point iteration.  The \(i\)-th residual observation is therefore
\begin{equation}
    r_i(\mathbf{u}_c)
    =
    y_{i,c}
    -
    f_i\!\left(
        \mathbf{x}_c,
        \{y_{j,c}\}_{j\neq i}
    \right),
    \qquad i\in[m].
    \label{eq:method_residual_observation}
\end{equation}
Consequently, residual data can be collected without solving a multidisciplinary analysis (MDA) problem at any training point. Each observation requires only the corresponding disciplinary evaluation needed to compute the residual in \Cref{eq:method_residual_observation}.
Because the implementation uses task-indexed multitask regression as described in Section~\ref{subsec:mtgp}, it is useful to represent the training set as
\begin{equation}
    \mathcal{D}
    =
    \left\{
        \left(
            (\mathbf{u}_{\ell},\tau_{\ell}),
            r_{\tau_{\ell}}(\mathbf{u}_{\ell})
        \right)
    \right\}_{\ell=1}^{N_{\mathcal{D}}},
    \qquad
    \tau_{\ell}\in[m],
    \label{eq:method_task_indexed_dataset}
\end{equation}
where \(\tau_{\ell}\) is the residual-task index.  When all residuals are observed at the same \(N\) augmented inputs, this representation is equivalent to the stacked \(\mathbf{U}\) and \(\mathbf{R}\) notation used in Section~\ref{sec:gp}; it simply expands each augmented input into
\(m\) task-indexed observations.

\subsubsection{Surrogate training}
The surrogate training phase consists of initial training followed by an active-learning loop. We initialize a BoTorch multitask GP model with a user-specified set of $n_0$ residual points generated using Latin hypercube sampling (LHS). In both the initial training phase and each subsequent active-learning iteration, new training inputs and targets are supplied to the surrogate model, and GP hyperparameters are fitted by maximizing the marginal log likelihood using a built-in BoTorch routine.

Active learning then proceeds for a user-specified budget of $n_{\mathrm{AL}}$ iterations. Determining stopping criteria falls outside the scope of this work but may be a worthwhile future extension.
At each active-learning iteration, a new candidate point $\mathbf{u}_i=(\x_i,\y_i)$ is selected for each task $i$ by solving
\begin{equation}
    \widetilde{\mathbf{u}}_i
    \in
    \operatorname*{arg\,max}_{\mathbf{u}\in\mathcal{U}}
    h_{i,\mathcal{D}}(\mathbf{u}),
    \qquad i\in[m].
    \label{eq:method_taskwise_acquisition}
\end{equation}
The acquisition function is the contour entropy, $h_{i,\mathcal{D}}(\mathbf{u})=H_{i,\mathcal{D}}(z_{i,\mathcal{D}}(\mathbf{u}))$. The maximization is inexpensive because it depends only on the MTGP posterior.
In the numerical implementation, \Cref{eq:method_taskwise_acquisition} is
solved with the L-BFGS-B algorithm~\cite{nocedal2006numerical} under the
normalized augmented-input bounds.  The selected observations are then appended
to the training set,
\begin{equation*}
    \mathcal{D}
    \leftarrow
    \mathcal{D}
    \cup
    \left\{
        \left(
            (\widetilde{\mathbf{u}}_i,i),
            r_i(\widetilde{\mathbf{u}}_i)
        \right)
        :
        i\in[m]
    \right\},
    \label{eq:method_dataset_update}
\end{equation*}
and the MTGP is retrained.  If hyperparameter optimization terminates
abnormally, the previous hyperparameters are retained and the model is
conditioned on the expanded dataset.  This stabilizes the active-learning loop
while still incorporating the new residual observations.

\subsubsection{Fixed-point prediction from the surrogate}
\label{subsection:method_fixed_point_prediction}

Once the residual surrogate has been trained, equilibrium states for new design
points are recovered without further evaluations of the expensive coupled
system.  For a prescribed design point \(\mathbf{x}_0\), the zero-residual
level set is approximated by
solving a nonlinear least-squares problem using the MTGP posterior mean:
\begin{equation}
    \widehat{\mathbf{y}}^\star_{\mathcal{D}}(\mathbf{x}_0)
    \in
    \operatorname*{arg\,min}_{\mathbf{y}}
    J_{\mathcal{D}}(\mathbf{y};\mathbf{x}_0),
    \qquad
    J_{\mathcal{D}}(\mathbf{y};\mathbf{x}_0)
    =
    \frac{1}{2}
    \left\|
        \widehat{\boldsymbol{\mu}}_{\mathcal{D}}
        \left(
            \mathbf{x}_0,\mathbf{y}
        \right)
    \right\|_2^2 .
    \label{eq:method_fixed_point_objective}
\end{equation}
Equivalently, \Cref{eq:method_fixed_point_objective} seeks the intersection
of the predicted zero-level sets
\begin{equation}
    \widehat{S}_{i,\mathcal{D}}(0;\mathbf{x}_0)
    =
    \left\{
        \mathbf{y}
        :
        \widehat{\mu}_{i,\mathcal{D}}
        \left(
            \mathbf{x}_0,\mathbf{y}
        \right)
        =
        0
    \right\},
    \qquad i\in[m].
    \label{eq:method_predicted_zero_sets}
\end{equation}
A candidate solution is accepted as an approximate equilibrium state if
\begin{equation}
    \left\|
        \widehat{\boldsymbol{\mu}}_{\mathcal{D}}
        \left(
            \mathbf{x}_0,
            \widehat{\mathbf{y}}^\star_{\mathcal{D}}(\mathbf{x}_0)
        \right)
    \right\|_2
    \leq
    \varepsilon_R,
    \label{eq:method_acceptance_criterion}
\end{equation}
for a prescribed residual tolerance \(\varepsilon_R\).  If no candidate satisfies
\Cref{eq:method_acceptance_criterion}, the optimizer returns only a
least-residual point and the surrogate is not considered to have identified a fixed point for that design. 

The objective in \Cref{eq:method_fixed_point_objective} is generally nonconvex, and multiple fixed points may exist. 
In the numerical examples presented in this paper, the least-squares objective is minimized using the modified Powell dog-leg method, a local optimization algorithm~\cite{nocedal2006numerical}. 
To reduce the risk of convergence to a local minimum, the optimization can be initialized from multiple coupling-variable guesses within the problem bounds $\mathcal{Y}$, either in series or in parallel. 
Because the Powell method is unconstrained and unbounded, it can identify fixed points that lie outside the prescribed bounds, although this may introduce extrapolation error as the distance from the training data increases. 

Gradients used by this method are computed through automatic differentiation of \Cref{eq:method_fixed_point_objective}. Because the optimization is performed on the surrogate model, whose evaluation cost is assumed to be negligible compared to that of the original system, the optimization cost is considered small, and the overall computational cost of the method is assumed to be dominated by surrogate training.

If a system-level output is required after the fixed point is recovered, it is evaluated as
\[
    \widehat{z}(\mathbf{x}_0)
    =
    g
    \left(
        \mathbf{x}_0,
        \widehat{\y}^\star_\mathcal{D}(\x_0)
    \right).
\]

\subsubsection{Validation against classical fixed-point iteration}
\label{subsec:method_validation}

The surrogate-predicted fixed points are validated against conventional MDA
solutions computed using {OpenMDAO}~\cite{Gray2019}.  For each test design
\(\mathbf{x}_q\), OpenMDAO is used to compute a reference equilibrium state
\(\mathbf{y}^{\star}_{\mathrm{FPI}}(\mathbf{x}_q)\) using the same disciplinary
equations as the surrogate-data generator.  When applicable, the OpenMDAO
analyses use \texttt{NonlinearBlockGS} as the nonlinear fixed-point solver and
\texttt{DirectSolver} as the associated linear solver.
The OpenMDAO reference implementation retains the default absolute and relative nonlinear convergence tolerances, both $10^{-10}$.

The fixed-point prediction error is measured by the Euclidean distance between
the surrogate prediction and the reference fixed point,
\begin{equation}
    e_y(\mathbf{x}_q)
    =
    \left\|
        \widehat{\mathbf{y}}^\star_{\mathcal{D}}(\mathbf{x}_q)
        -
        \mathbf{y}^{\star}_{\mathrm{FPI}}(\mathbf{x}_q)
    \right\|_2 .
    \label{eq:method_validation_error}
\end{equation}
These OpenMDAO solutions are used only for validation in the numerical
experiments; they are not used to train the MTGP surrogate or to select
active-learning samples. 

\section{Numerical Experiments}
\label{section:numerical-experiments}

In this section, we demonstrate our residual surrogate method on three low-dimensional coupled system examples. They include two feedback-coupled systems with two disciplines each and a larger four-discipline system with both feedback and feed-forward coupling.
For these experiments, all coupling variables are taken to be scalar-valued, although this need not be the case in practice.

For each experiment, an initial training set
\[
    \mathcal{D}_0
    =
    \left\{
        (\mathbf{x}^{(j)},\mathbf{y}^{(j)})
    \right\}_{j=1}^{n_0}
    \subset \mathcal{X}\times \prod_{i=1}^m \mathcal{Y}_i
\]
is generated by Latin hypercube sampling (LHS)~\cite{mckay1979lhs} over the augmented input domain. 
All \(m\) residual components are evaluated at each seed point, totaling \(n_0m\) initial residual observations used to train a residual surrogate.

We implement the residual multitask GP model described in Section~\ref{sec:gp}. For comparison, we also repeat several experiments using a collection of conventional single-task GPs, which map design and coupling inputs to coupling variable outputs directly, as is common in the current state of the art. Separately, we also repeat these experiments using a collection of independent, single-task residual GP models to isolate the effect of cross-task covariance in MTGP regression.

Surrogates that employ MTGP regression use the ICM covariance structure~\cite{Bonilla2007multitask}.
For all surrogates, we set a constant prior mean of zero and add a uniform nugget term of $10^{-6}$ for numerical stability.
After initialization, the surrogate model is adaptively updated for \(n_{\mathrm{AL}}\) active-learning iterations using the entropy acquisition method described in Section~\ref{sec:entropy-active-learning}.
At each iteration, one new residual observation is acquired for each task, for a total of $m(n_0+n_\mathrm{AL})$ residual evaluations at the conclusion of active learning.

Within each example, results are compared using the relative surrogate prediction accuracy and the number of component evaluations. 
Surrogate accuracy is monitored using a fixed set of test design points $\left\{
        \mathbf{x}_q
    \right\}_{q=1}^{N_{\text{test}}}
    \subset \mathcal{X},$
chosen before training using LHS unless otherwise stated. 
At each active-learning iteration, the current surrogate is used to predict the equilibrium coupling variables at all $N_{\text{test}}$ points.
Equilibrium points are found using the proposed least-squares optimization method described in Section~\ref{subsection:method_fixed_point_prediction}.
Unless otherwise stated, the residual-norm acceptance tolerance in Eq.~\ref{eq:method_acceptance_criterion} is $\varepsilon_R=10^{-6}$. If fixed-point recovery fails, the optimization is restarted from randomized coupling-variable guesses, with at most 16 restarts.
Unless otherwise stated, reference equilibrium points are computed independently using OpenMDAO, applying nonlinear block Gauss--Seidel fixed-point iteration to systems with feedback coupling. 
Crucially, the surrogate is not retrained separately for each test point; a single surrogate iterate is used for all $N_{\text{test}}$ predictions.

Unless otherwise stated, error is reported as the 2-norm of the difference between the surrogate-predicted fixed point and the OpenMDAO reference solution after normalizing each coupling variable by its prescribed bounds. This normalized error makes the reported convergence histories comparable across coupling variables with different physical units and magnitudes, using the prescribed coupling-variable bounds introduced for each problem in the following numerical experiments. Because the normalization depends explicitly on these bounds, the resulting normalized error is not invariant to the choice of bounds, and direct comparisons of error magnitude across different systems are difficult, as each system has a different set of coupling-variable bounds. Nevertheless, comparisons of relative error between experiments on the same system using the same bounds remain valid, and the relative decrease in error magnitude is also informative for comparisons across different systems.

Each experiment is repeated 20 times with different initial LHS designs. Convergence plots report the mean error over these 20 repetitions, with shaded envelopes showing the minimum and maximum error at each iteration.

\subsection{Satellite example}
\label{sec:satellite}
\begin{figure}[ht]
    \centering
    \begin{tikzpicture}[
        node distance=2.2cm,
        block/.style={rectangle, draw, minimum height=1.2cm, minimum width=3cm, align=center, fill=white},
        smallblock/.style={rectangle, draw, minimum height=0.9cm, minimum width=1.2cm, align=center},
        thickarrow/.style={->, thick}
    ]
        
        \node[block] (c1) {Component 1\\[2pt] $y_1=f_1(x_1,x_2,x_3,y_2)$};
        \node[block, below right=0.5cm and 0.5cm of c1] (c2) {Component 2\\[2pt] $y_2=f_2(x_1,x_4,x_5,y_1)$};

        \node[smallblock, above=0.5cm of c1] (x1) {$x_1, x_2, x_3$};
        \draw[thickarrow] (x1.south) -- (c1.north);
        \node[smallblock] at (x1 -| c2) (x2) {$x_1, x_4, x_5$};
        \draw[thickarrow] (x2.south) -- (c2.north);

        \draw[thickarrow] (c1.east) -| (c2.north);
        \draw[thickarrow] (c2.west) -| (c1.south);
        
    \end{tikzpicture}
    \caption{$\textrm{N}^2$ diagram of the satellite problem.}
    \label{fig:satellite_block_diagram}
\end{figure}
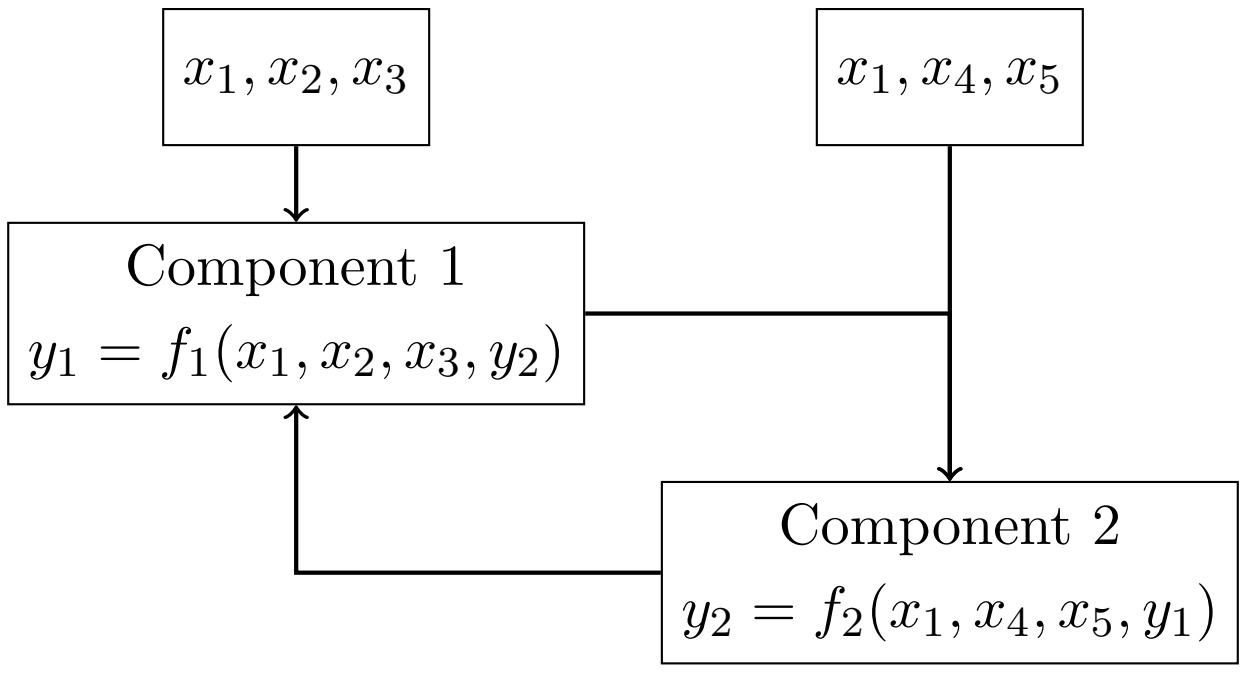

This experiment is adapted from~\citet{Sankararaman2012satellite}. 
The coupled model has two components with coupling variables
\( y_1\in[6,12] \)
and
\( y_2\in[6,20] \),
and a design input vector \(\mathbf{x}\in[0,2]^5\). The $\textrm{N}^2$ diagram for this system is shown in \Cref{fig:satellite_block_diagram}. 
The residual equations in closed form are
\begin{equation}
    r_1 = y_1 - \left( x_1^2+2x_2-x_3+2\sqrt{y_2} \right), 
    \qquad
    r_2 = y_2 - \left( x_1x_4+x_4^2+x_5+y_1 \right).
    \label{eq:satellite-residuals}
\end{equation}
For this example, \(n_0=8\) and \(n_{\mathrm{AL}}=142\), giving 150 evaluations per residual and 300 total residual evaluations. The size of the test set is $N_{\text{test}}=10$. 

\begin{figure}[tbp]
    \centering
    \includegraphics[width=0.8\linewidth]{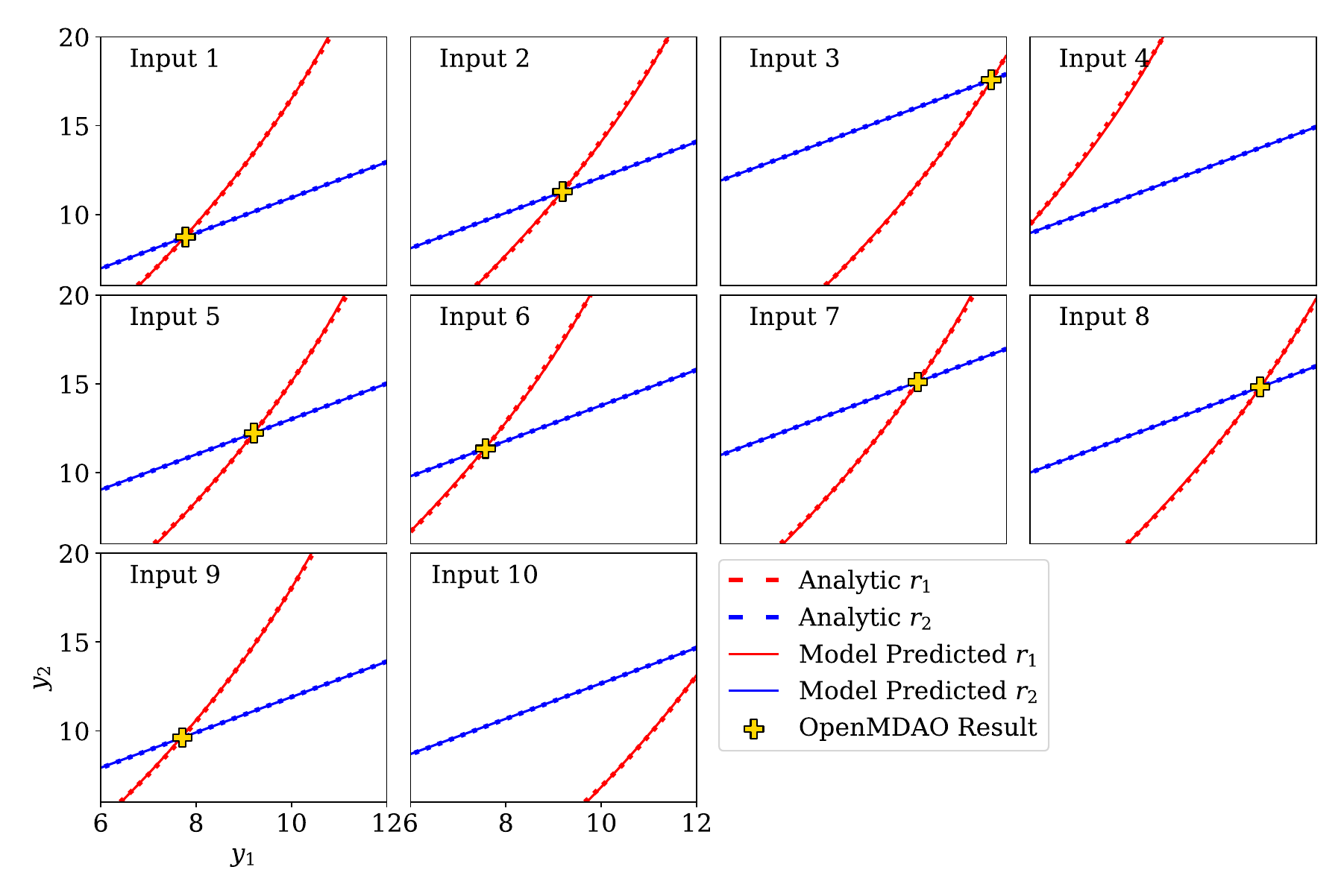}
    \caption{Comparison of zero-residual contours for the satellite system at ten design-variable inputs. OpenMDAO fixed points are also shown. Some contour intersections occur outside the prescribed bounds on \(y_1\) and \(y_2\), as in inputs 4 and 10, which highlights the importance of selecting coupling-variable bounds appropriate for the equilibrium states of interest.}
    \label{fig:satellite-contours}
\end{figure}

Figure~\ref{fig:satellite-contours} shows the surrogate-predicted zero-residual level sets overlaid with the true analytic zero-residual level sets for all 10 test points, using a single residual GP trained with our method. Reference solutions computed using Newton's method in OpenMDAO are also shown.
These contour plots illustrate that the residual surrogate learns a mapping for the entire design space in one shot, without needing additional training between predictions.

\begin{figure}[tbp]
    \centering
    \begin{subfigure}{\linewidth}
        \centering
        \includegraphics[width=1.0\linewidth]{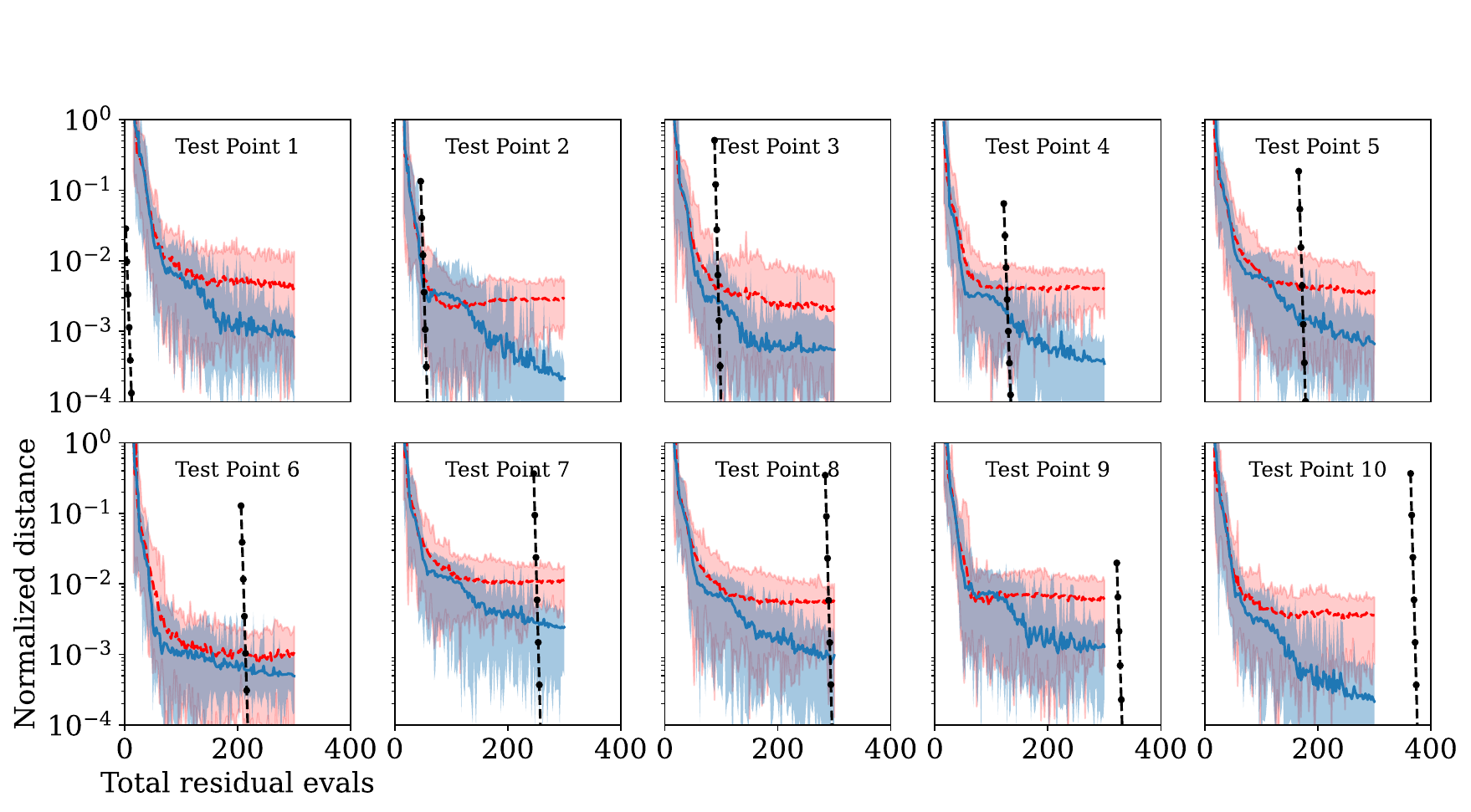}
    \end{subfigure}
    \par\medskip
    \begin{subfigure}{1\linewidth}
        \centering
        \includegraphics[width=\linewidth]{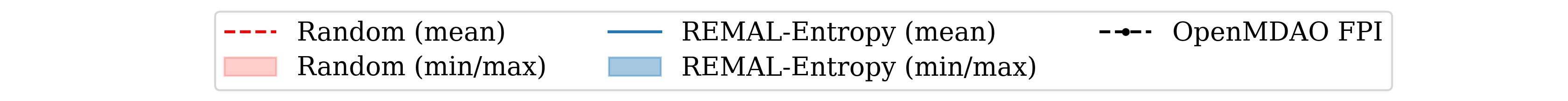}
    \end{subfigure}
    \caption{Convergence history for the satellite problem: normalized distance from the OpenMDAO reference fixed point at 10 test inputs over 142 active-learning iterations, starting from 8 initial seed points.}
    \label{fig:satellite-errors}
\end{figure}

Figure~\ref{fig:satellite-errors} then compares the mean error histories of 20 actively learned residual surrogates for these test points, as a function of the number of component evaluations, for two acquisition methods: entropy and a baseline LHS-based random sampling method. The error at each cumulative iteration of Newton's method in OpenMDAO is included on the same axes as a reference, with the final OpenMDAO result for each point serving as the reference fixed-point solution used to compute the error metric.

The error histories in Fig.~\ref{fig:satellite-errors} show that, within the allotted evaluation budget, both entropy and random acquisition achieve a reduction of roughly three orders of magnitude in normalized prediction error over the course of active learning from the initial surrogate model. Surrogate predictions using the entropy acquisition strategy exhibit significantly lower error than those using the random acquisition strategy for all points, with the difference exceeding one order of magnitude at best.

While the absolute accuracy of the surrogate predictions does not match that of the OpenMDAO FPI result, the evaluations needed to compute the FPI result are cumulative: by the ninth test point, the total number of evaluations needed for FPI exceeds our allotted evaluation budget. We acknowledge that the number of FPI evaluations may be reduced by loosening the specified convergence tolerance, but the cumulative total will still eventually exceed the training budget of the GP.

Notably, the true equilibrium points for designs 4 and 10 fall outside the prescribed coupling-variable bounds.
While the least-squares root-finding method is able to recover points outside the bounds, their accuracy is limited by GP extrapolation as the recovered points move farther from the training data.

\subsubsection{Comparison with a conventional surrogate}

We compare the multitask residual surrogate method against a conventional decoupled multidisciplinary surrogate, in which each discipline is replaced with an independent, single-task GP model that maps design and coupling inputs directly to its coupling-variable output. Fixed-point solutions to the coupled system are then predicted by applying Newton's method to the resulting system of surrogates. This conventional surrogate is implemented using the same software libraries as our multitask residual surrogate, allowing for a direct comparison between the two approaches.

\begin{figure}[ht!]
    \centering
    \includegraphics[width=0.8\linewidth]{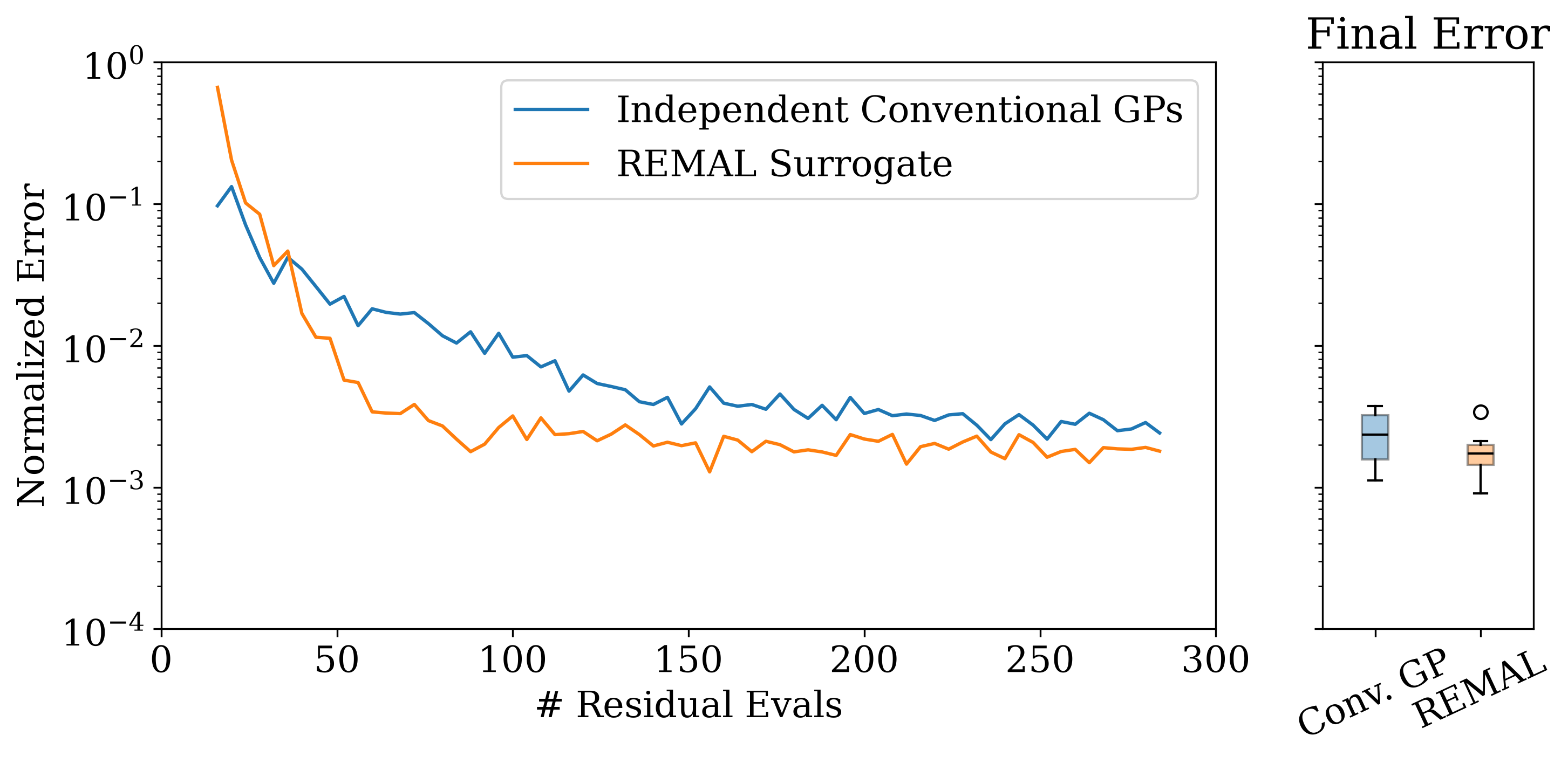}
    \caption{Comparison of residual surrogate prediction error with a conventional system of coupled single-task GP surrogates that map design and coupling inputs directly to coupling variable values. Both surrogates are evaluated at a single design point and trained using a random acquisition strategy; results are averaged over 20 repetitions. The box plots indicate the final error distribution after active learning.}
    \label{fig:remal-vs-conventional}
\end{figure}

Using both surrogates, we conduct the following ablation study on the satellite example. Each surrogate is initialized with an LHS training set of $n_0=8$ observations per residual and then undergoes $n_{\mathrm{AL}}=142$ iterations of active learning using a random acquisition strategy. At each iteration, the surrogate posteriors are used to predict the fixed point at the design input $\x = [1,1,1,1,1]$, the center of the design domain. 
This experiment is repeated 20 times using independent random seeds, and the results are averaged.
The resulting prediction error histories for both surrogates are plotted in Fig.~\ref{fig:remal-vs-conventional}.

Though this result is limited to a single design point, the multitask residual surrogate achieves a faster decrease in error and a lower final error compared to the conventional multidisciplinary surrogate. In particular, the residual surrogate's error falls below that of the conventional GP after roughly 10 of the 142 active-learning iterations and remains lower for the remainder of active learning.

\subsection{Aerostructures example}
\label{subsec:aerostrux}
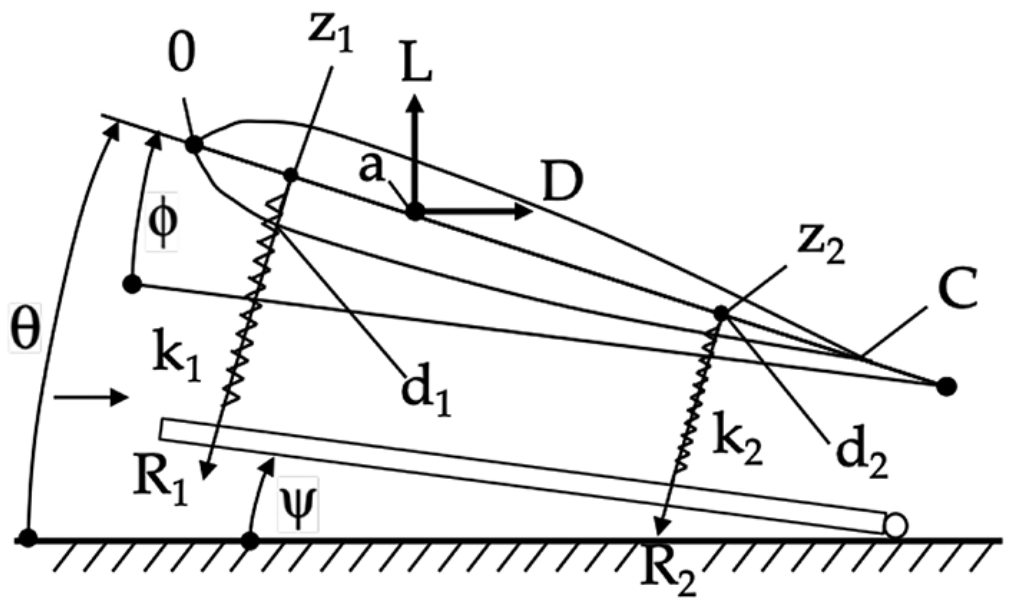
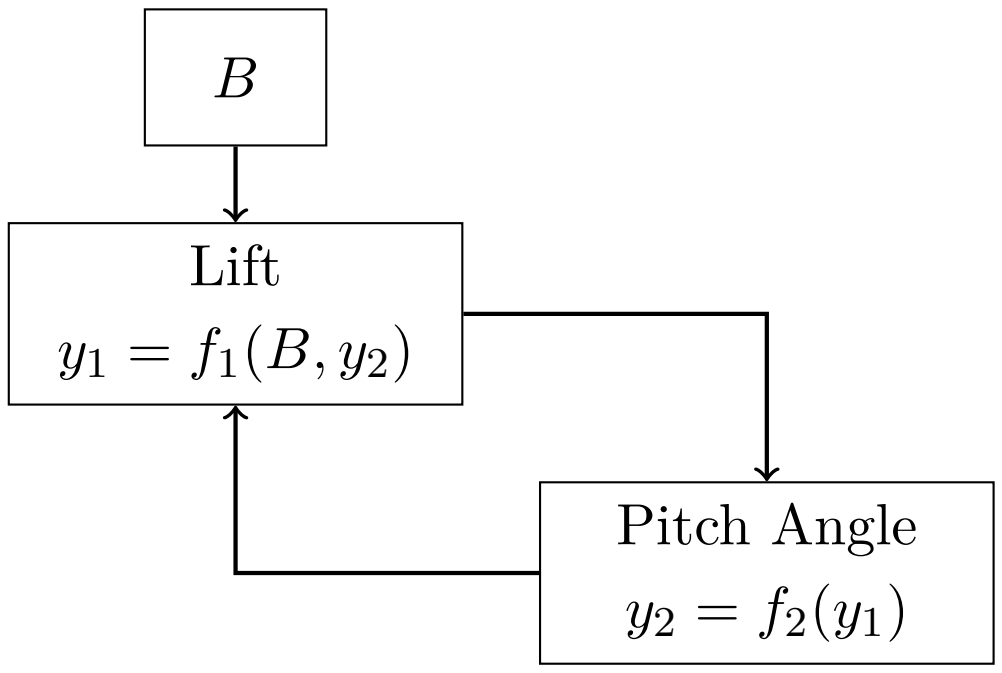
\begin{figure}[htb!]
    \centering
    \begin{subfigure}{.4\textwidth}
        \includegraphics[width=1\linewidth]{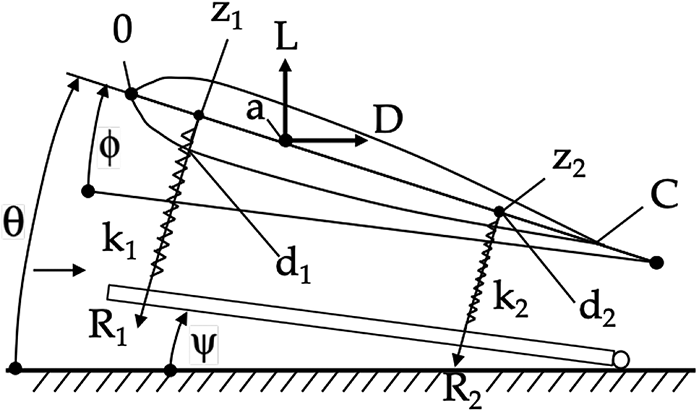}
    \caption{Aerostructures airfoil setup~\cite{ghoreishi2020aerostructures}.}
    \label{fig:aeroelastic_diagram}
    \end{subfigure}%
    \begin{subfigure}{.5\textwidth}
        \centering
            \begin{tikzpicture}[
        node distance=2.2cm,
        block/.style={rectangle, draw, minimum height=1.2cm, minimum width=3cm, align=center, fill=white},
        smallblock/.style={rectangle, draw, minimum height=0.9cm, minimum width=1.2cm, align=center},
        thickarrow/.style={->, thick}
    ]
        
        \node[block] (c1) {Lift\\[2pt] $y_1=f_1(B,y_2)$};
        \node[block, below right=0.5cm and 0.5cm of c1] (c2) {Pitch Angle\\[2pt] $y_2=f_2(y_1)$};

        \node[smallblock, above=0.5cm of c1] (x1) {$B$};
        \draw[thickarrow] (x1.south) -- (c1.north);

        \draw[thickarrow] (c1.east) -| (c2.north);
        \draw[thickarrow] (c2.west) -| (c1.south);
        
    \end{tikzpicture}
    \caption{$\textrm{N}^2$ diagram.}
    \label{fig:aerostrux_block_diagram}
    \end{subfigure}
    \caption{Aerostructures problem setup and coupling structure.}
    \label{fig:aerostructural_overview}
\end{figure}

The second example is adapted from~\citet{ghoreishi2020aerostructures}. 
It represents a two-dimensional aerostructural system consisting of an elastically constrained lifting body in a fluid flow. 
A notional diagram of the setup is shown in \Cref{fig:aerostructural_overview}, reproduced from~\citet{ghoreishi2020aerostructures}. 
The two coupling variables are steady-state lift $y_1$ and pitch angle $y_2$, given by
\[ y_1 \in [0,300], \qquad y_2 \in [-\pi/2,\pi/2]. \]
The scalar design variable \(B\in[0,300)\) is the span of the lifting surface in centimeters. The disciplinary equations are
\begin{gather*}
    y_1 =
    qBC
    \left(
        2\pi(y_2+\psi)
        +
        r
        \left[
            1
            -
            \cos
            \left(
                \frac{\pi(y_2+\psi)}{2\theta_0}
            \right)
        \right]
    \right),
    \label{eq:coupling-lift} \\
    y_2 =
    \left(
        \frac{y_1}{k_1(1+p)}
        -
        \frac{y_1p}{k_2(1+p)}
    \right)
    \frac{1}{C(z_2-z_1)}.
    \label{eq:coupling-phi}
\end{gather*}
The residuals are
\begin{gather*}
    r_1 = y_1-f_1(B,y_2), \qquad
    r_2 = y_2-f_2(y_1).
\end{gather*}
For this example, \(n_0=8\) and \(n_{\mathrm{AL}}=92\), totaling 100 evaluations per residual and 200 combined residual evaluations.

\begin{figure}[tbp]
    \centering
    \includegraphics[width=0.8\linewidth]{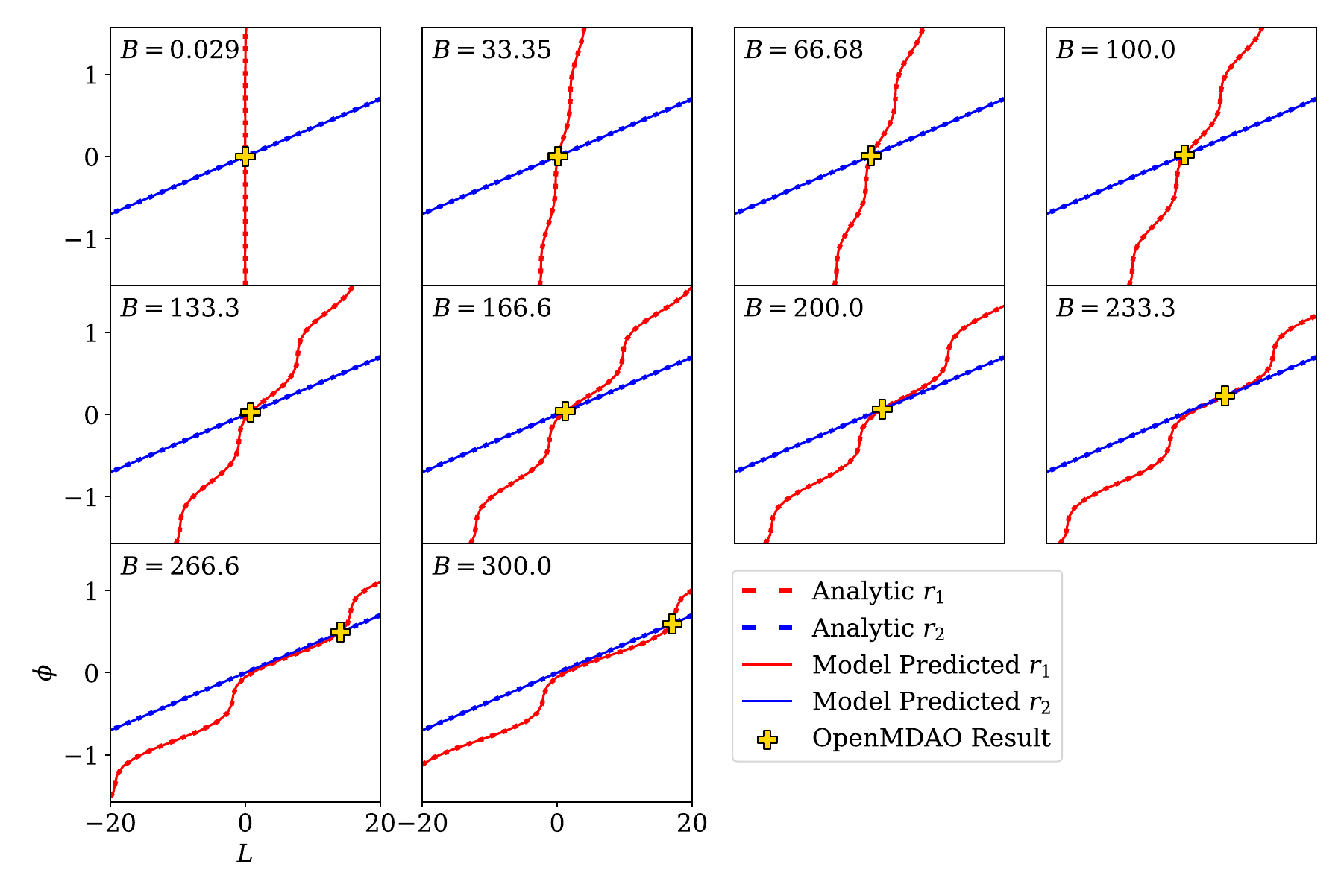}
    \caption{Comparison of zero-residual contours for the aerostructures system at ten design-variable inputs $B$. OpenMDAO fixed points are also shown.}
    \label{fig:aerostrux-contours}
\end{figure}

Figure~\ref{fig:aerostrux-contours} shows surrogate-predicted and true zero-residual contours for $N_{\text{test}}=10$ values of \(B\). 
The selected values are evenly spaced over the design-variable domain and are shown in increasing order. 
The OpenMDAO fixed points are also shown. 
As in the satellite case, these contour plot results illustrate that the residual surrogate learns a mapping for the entire design space.

\begin{figure}[tbp]
    \centering
    \begin{subfigure}{\linewidth}
        \centering
        \includegraphics[width=1.0\linewidth]{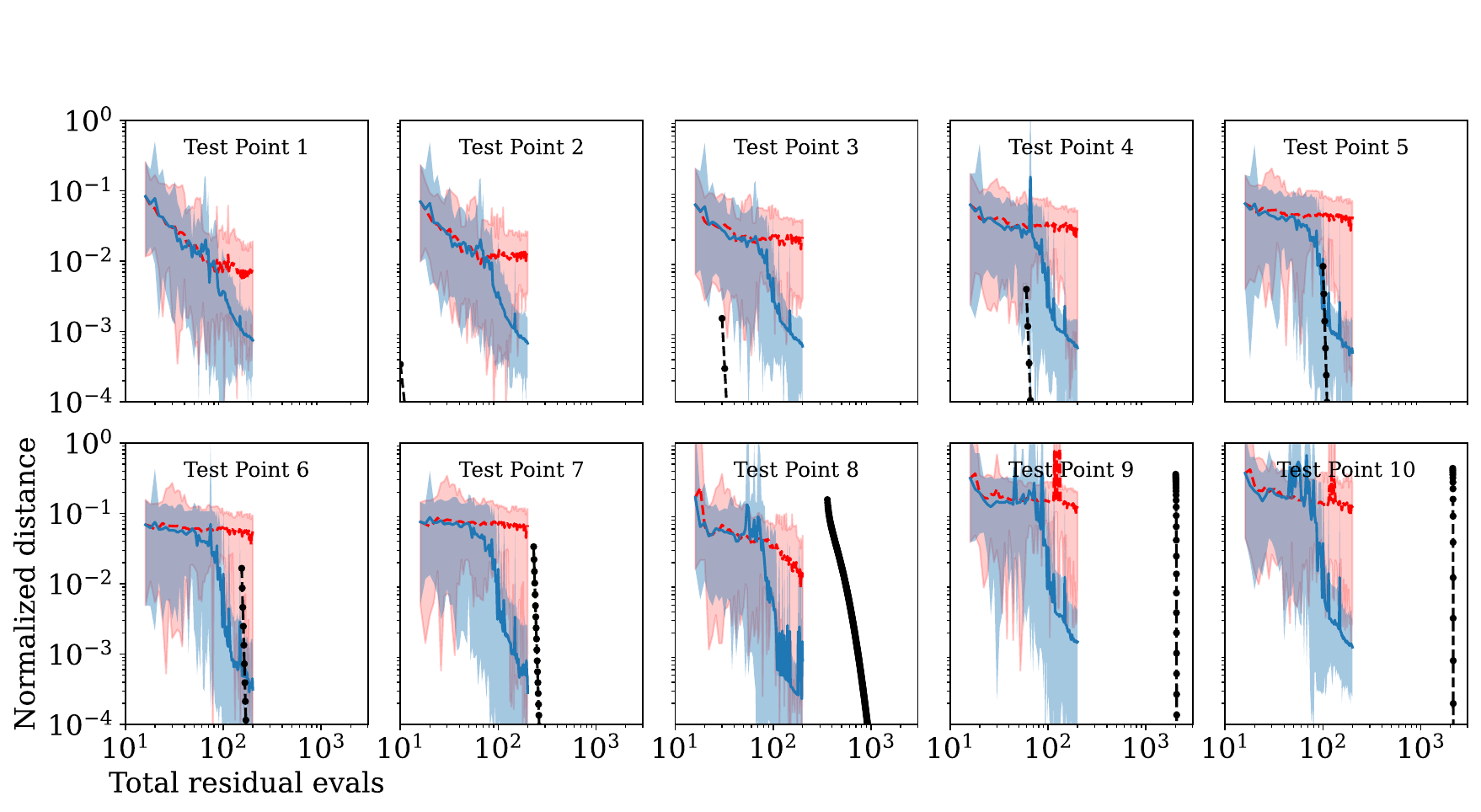}
    \end{subfigure}
    \par\medskip
    \begin{subfigure}{1\linewidth}
        \centering
        \includegraphics[width=\linewidth]{figures/legend.png}
    \end{subfigure}
    \caption{Convergence history for the aerostructures problem: normalized distance from the OpenMDAO reference fixed point at 10 test inputs over 92 active-learning iterations, starting from 8 initial seed points.}
    \label{fig:aerostrux-errors}
\end{figure}

Figure~\ref{fig:aerostrux-errors} compares the normalized prediction error histories for the aerostructures problem. For all ten test inputs, entropy-based acquisition yields a lower final mean error than random acquisition within the same residual-evaluation budget.

\subsection{Turbine example}

\begin{figure}[ht]
    \centering
    \begin{tikzpicture}[
        node distance=2.2cm,
        block/.style={rectangle, draw, minimum height=1.2cm, minimum width=3cm, align=center},
        smallblock/.style={rectangle, draw, minimum height=0.9cm, minimum width=1.2cm, align=center},
        thickline/.style={->, thick}
    ]
        
        % Main blocks
        \node[block] (heat) {Heat Transfer\\[2pt] $y_1=f_1(x_1)$};
        \node[block, right=1.5cm of heat] (life) {Lifetime\\[2pt] $y_2=f_2(x_2,y_1,y_3)$};
        \node[block, right=1.5cm of life] (econ) {Economics\\[2pt] $y_4=f_4(x_4,y_2,y_3)$};
    
        % Top input nodes
        \node[smallblock] (x1) [above=1cm of heat] {$x_1$};
        \node[smallblock] (x2) [above=1cm of life] {$x_2$};
        \node[smallblock] (x4) [above=1cm of econ] {$x_4$};
        
        % Bottom left input and block
        \node[block, below=1cm of life] (perf) {Performance\\[2pt] $y_3=f_3(x_3,y_2,y_4)$};
        \node[smallblock, left=1.2cm of perf] (x3) {$x_3$};
        
        % Output block (right side)
        \node[smallblock, right=1.5cm of econ] (q) {$q$};
        
        % Arrows from input boxes
        \draw[thickline] (x1) -- (heat);
        \draw[thickline] (x2) -- (life);
        \draw[thickline] (x4) -- (econ);
        
        % Arrows between main blocks
        \draw[thickline] (heat) -- (life);
        \draw[thickline] (life) -- (econ);

        \draw[thickline, very thick] ([xshift=-3pt]life.south) -- ([xshift=-3pt]perf.north);
        \draw[thickline, very thick] ([xshift=3pt]perf.north) -- ([xshift=3pt]life.south);
        
        % Performance block arrows
        \draw[thickline] (x3) -- (perf);
        \draw[thickline] ([yshift=-3pt]perf.east) -| ([xshift=3pt]econ.south);
        \draw[thickline, very thick] ([xshift=-3pt]econ.south) |- ([yshift=3pt]perf.east);
        
        % Output arrow
        \draw[thickline] (econ) -- (q);
    \end{tikzpicture}
    \caption{Diagram of the modified turbine economics model. Added feedback couplings are shown as thick arrows.}
    \label{fig:turbine_feedback_block_diagram}
\end{figure}
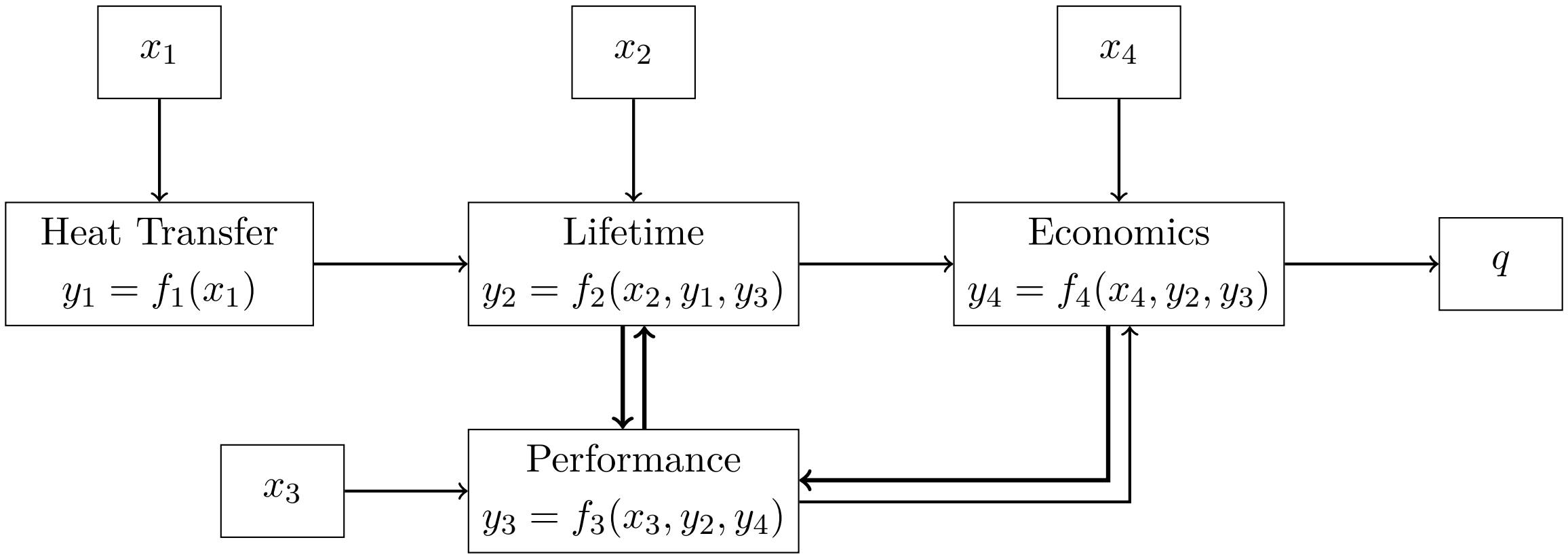

The third example is adapted from Jakeman et al.~\cite{jakeman2022adaptive}. 
It models a gas-turbine system with four disciplines: a blade heat-transfer model, a blade-lifetime model, a turbine-performance model, and an economics model. 
The multi-fidelity structure in the source work is omitted here so that the example can be used as a single-fidelity coupled-system test case, and the coupling equations are modified to introduce feedback between certain disciplines. 
The model has four coupling variables and an 11-dimensional design vector \(\mathbf{x}\).
The system-level output is the turbine revenue, \(q=y_4=r_{\mathrm{econ}}\). 
A block diagram of this system is shown in Fig.~\ref{fig:turbine_feedback_block_diagram}.
A full description of the turbine system, including coupling variables, design inputs, and constants, is presented in Appendix~\ref{appendix:turbine-equations}.

\begin{figure}[tbp]
    \centering
    \includegraphics[width=1.0\linewidth]{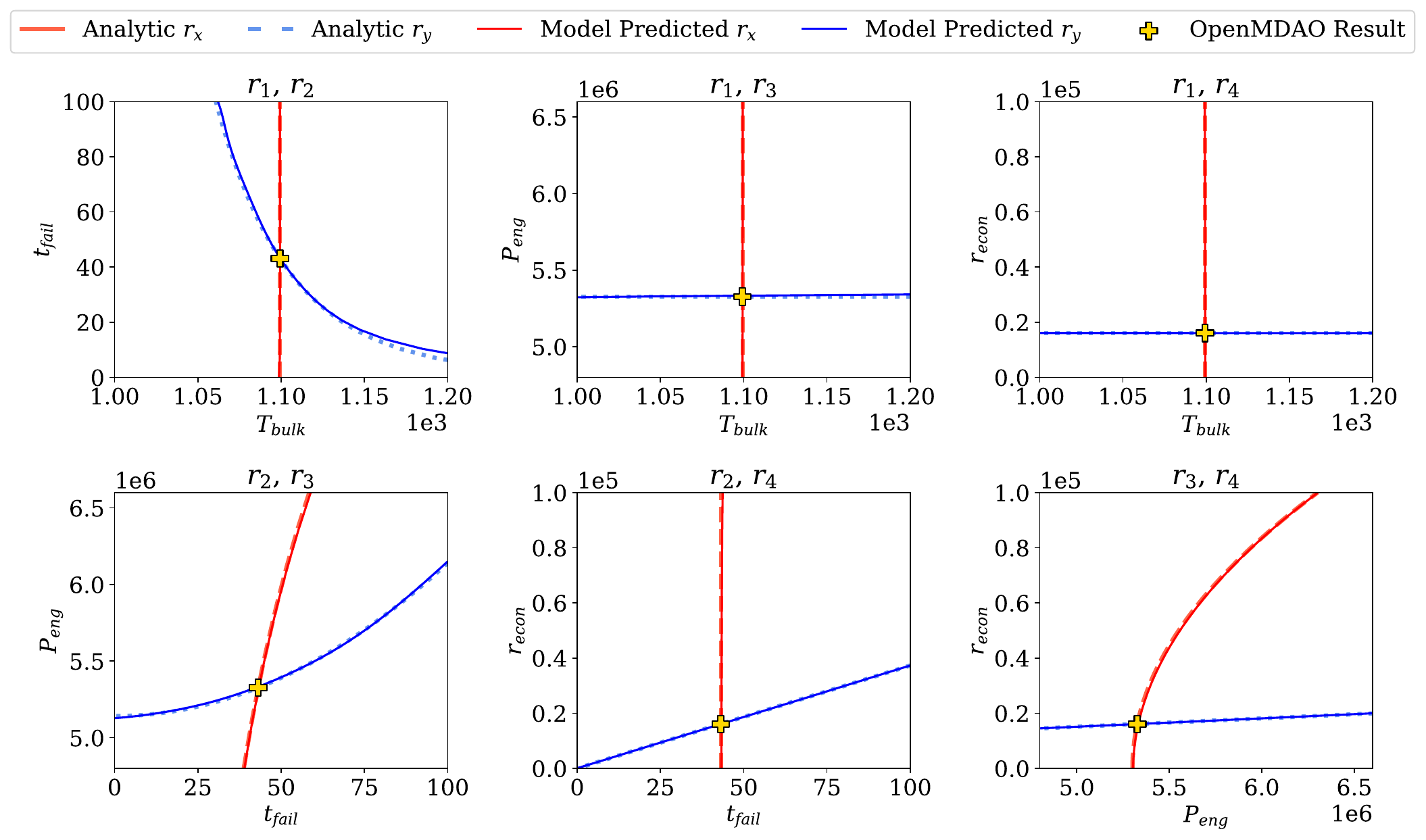}
    \caption{Pairwise plots of zero-residual contours for the turbine system. 
    Feedback exists between disciplines \(y_2\) and \(y_3\) (\(t_{fail}\) and \(P_{eng}\)) and between \(y_3\) and \(y_4\) (\(P_{eng}\) and \(r_{econ}\)).
    }
    \label{fig:turbine_contours}
\end{figure}

\begin{figure}[tbp]
    \centering
    \begin{subfigure}{\linewidth}
        \centering
        \includegraphics[width=1.0\linewidth]{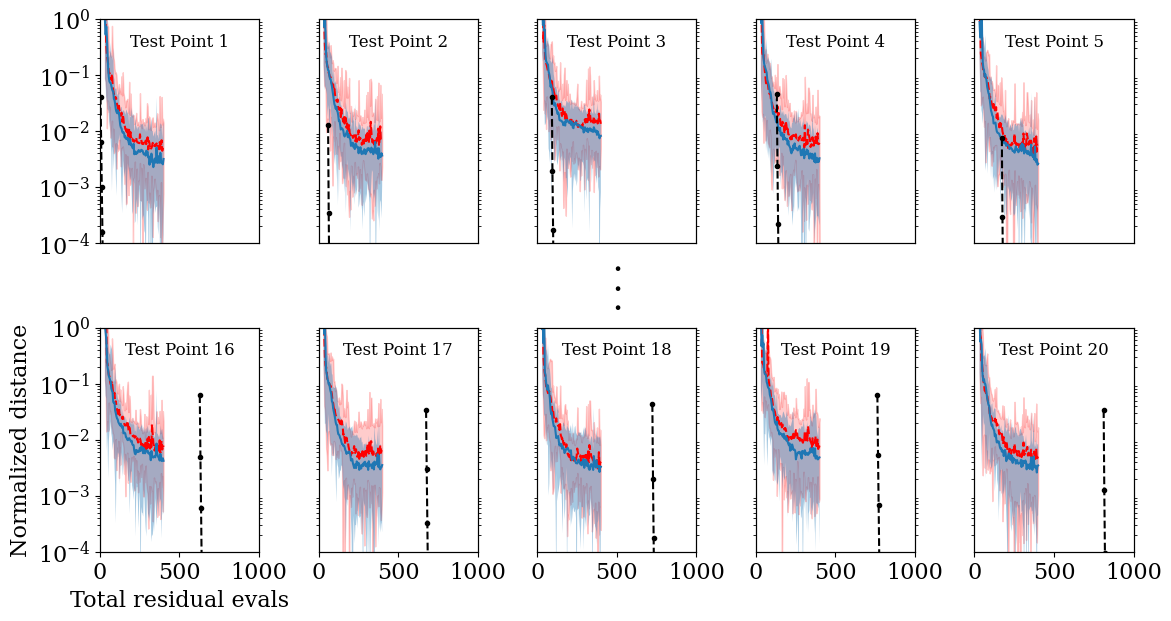}
    \end{subfigure}
    \par\medskip
    \begin{subfigure}{1\linewidth}
        \centering
        \includegraphics[width=\linewidth]{figures/legend.png}
    \end{subfigure}
    \caption{Normalized error history for the modified feedback-coupled turbine problem over 92 active-learning iterations, starting from 8 initial seed points. Results are reported over 20 repetitions and $N_{\text{test}}=20$ test inputs.}
    \label{fig:turbine_errors}
\end{figure}

For this example, \(n_0=8\) and \(n_{\mathrm{AL}}=92\), giving 100 evaluations per residual and 400 total residual evaluations. 
Unlike the satellite and aerostructures examples, the turbine system has four coupling variables, making it more challenging to visualize in two dimensions. Figure~\ref{fig:turbine_contours} presents pairwise plots of the four-dimensional residual system for a representative test input.
Figure~\ref{fig:turbine_errors} shows the corresponding normalized error histories.

The convergence histories in \Cref{fig:turbine_errors} show that entropy-based acquisition reduces the mean normalized fixed-point prediction error to the order of \(10^{-3}\) after 400 total residual evaluations and outperforms random acquisition over the same budget.
Within the 20-test-point validation budget used here, the surrogate becomes more evaluation-efficient than OpenMDAO after roughly 10 test points.
The trained surrogate can be reused for additional design points without further residual evaluations, so its relative cost continues to decrease as the number of required system analyses increases.

\subsection{Cross-task covariance ablation study} We describe another ablation study, comparing the multitask residual surrogate method against a residual surrogate with cross-task covariance set to zero. This is intended to isolate the effect of learning task correlations with an MTGP model while keeping the data, training, and fixed-point recovery steps unchanged.

\begin{figure}[htb!]
\centering \includegraphics[width=0.9\linewidth]{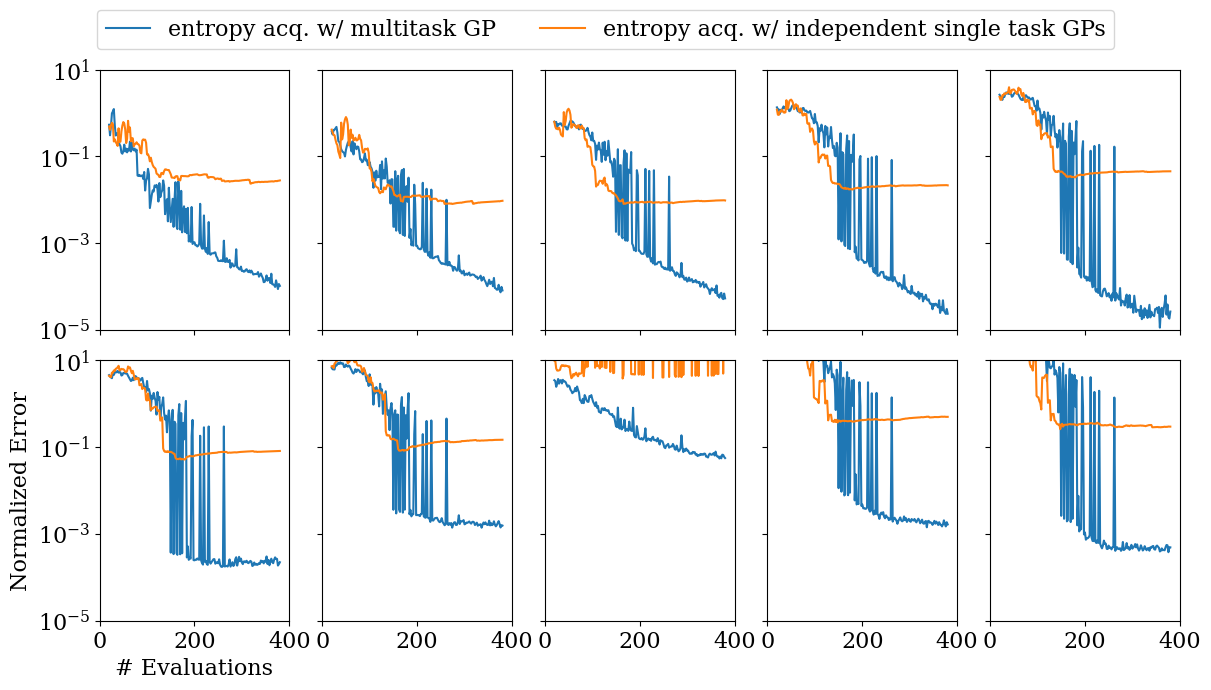} \caption{Comparison of mean prediction error for the aerostructures system using a multitask residual surrogate and a residual surrogate with cross-task correlations disabled.} \label{fig:multitask-vs-uncorrelated} \end{figure}

Using both surrogates, we conduct this ablation study on the aerostructures example. Each surrogate is initialized with an LHS training set of $n_0=8$ observations per residual and then undergoes $n_{\mathrm{AL}}=192$ iterations of active learning using the entropy acquisition strategy. At each iteration, the surrogate posteriors are used to predict the fixed point at $N=10$ linearly spaced designs (see Section~\ref{subsec:aerostrux}). This experiment is repeated for 20 independent random seeds, and the results are averaged. The resulting prediction error histories for both surrogates are plotted in Fig.~\ref{fig:multitask-vs-uncorrelated}.
Using the entropy acquisition function, the correlated multitask surrogate significantly outperforms the surrogate with correlations ignored.

\section{Conclusions}
\label{sec:conclusions}
We introduce a residual-based surrogate for coupled systems that improves computational efficiency over fixed-point iteration when repeated evaluations are required. 
Using a residual formulation of the system, a multitask GP models all component residuals and their correlations, with entropy-based active learning to update the surrogate efficiently. 
This acquisition strategy is shown to outperform random sampling on average when training the GP.

Once the surrogate is sufficiently trained, equilibrium states of the system for user-specified inputs can be extracted by finding the common intersection point of all per-task zero-residual contours, which are described by the posterior mean of the GP.
Prediction of additional fixed points does not require any further component evaluations or training, as the surrogate is trained on the entire input space of the system at once.
We have demonstrated the method on satellite, aerostructures, and turbine coupled systems, with additional comparisons against conventional surrogates and an ablation study of cross-task covariance.

As with other statistical surrogate methods, a principal limitation of our approach is the upfront computational cost associated with training the GP surrogate.
We acknowledge that, within the evaluation budget selected for each numerical example, the surrogate does not attain the same level of accuracy as FPI implemented in OpenMDAO, which typically converges to machine precision in fewer evaluations.
From a practical perspective, however, error norms on the order of $0.1\%$ of the normalized coupling-variable space (achieved in the satellite example) are often sufficient for mid-fidelity applications.
The advantages of the surrogate compound as the number of system evaluations grows, particularly in outer-loop applications such as MDO and digital twin modeling.

\section{Acknowledgments}
This research was supported by 
the National Science Foundation project CMMI-2552620 
and the Rising Researcher award ICDS\_RR25\_027416 from Penn State's Institute for Computational \& Data Sciences (ICDS) (RRID: SCR\_025154). 
The authors of this work also recognize ICDS for providing access to computational research infrastructure within the Roar Core Facility (RRID: SCR\_026424).

\section{Data availability and replication of results}
Software written for this work may be found at 
\url{https://github.com/csdlpsu/remdo}.

\clearpage
\bibliography{references}

\clearpage
\appendix
\section{Residual equations of the turbine system}
\label{appendix:turbine-equations}

Descriptions of named constants, design variables, and coupling variables for the turbine system are given in the following tables.
The following subsections present the residual equations for each discipline of the turbine system in detail.
\begin{table}[ht]
\centering
\begin{tabular}{ c c c c }
    \hline
    \textbf{Component} & \textbf{Description} & \textbf{Unit} & \textbf{Input}\\
    \hline\hline
    $T_{c_j}$   & Coolant temperature in chamber $j\in\{1,2,3\}$ & $K$      & $x_1$ \\
    $k$         & Blade thermal conductivity & $W/(m \cdot K)$                & $x_1$ \\
    $h_{le}$    & Leading-edge temperature & $K$  & $x_1$ \\
    $h_{te}$    & Trailing-edge temperature & $K$ & $x_1$ \\
    $P_{lm}$    & Larson--Miller parameter & -                                 & $x_2$ \\
    $\dot{m}$   & Coolant mass flow rate & $kg/s$                             & $x_3$ \\
    $T_g$       & External gas flow temperature & $K$                         & $x_3$ \\
    $F_{perf}$  & Performance factor & -                                      & $x_3$ \\
    $F_{econ}$  & Economics factor & -                                        & $x_4$ \\
    \hline
\end{tabular}
\caption{Summary of turbine model input components. Surface numbering conventions follow those in \Cref{fig:turbine_fem}.}
\label{table:turbine-input-components}
\end{table}

\begin{table}[ht]
\centering
\begin{tabular}{ c c }
    \hline
    \textbf{Design Input} & \textbf{Components} \\
    \hline\hline
    $x_1$ & $\left[ T_{c_1}, T_{c_2}, T_{c_3}, k, h_{le}, h_{te} \right]^T$ \\
    $x_2$ & $P_{lm}$ \\
    $x_3$ & $\left[ \dot{m}, T_g, F_{perf} \right]^T$ \\
    $x_4$ & $F_{econ}$ \\
    \hline
\end{tabular}
\caption{Summary of turbine model inputs.}
\label{table:turbine-inputs}
\end{table}

\begin{table}[ht]
\centering
\begin{tabular}{ c c c c }
    \hline
    \textbf{Task Index} & \textbf{Coupling Variable} & \textbf{Bounds} & \textbf{Description} \\
    \hline\hline
    1 & $y_1=T_{bulk}$ & [1000, 1200] & Bulk metal temperature ($K$) \\
    2 & $y_2=t_{fail}$ & [0.01, 100] & Blade lifetime ($hr$) \\
    3 & $y_3=P_{eng}$ & [4.8$\mathrm{e}$+6, 6.6$\mathrm{e}$+6] & Maximum turbine power ($W$) \\
    4 & $y_4=r_{econ}$ & [0, 1.0$\mathrm{e}$+5] & Turbine revenue \\
    \hline
\end{tabular}
\caption{Summary of turbine model coupling variables.}
\label{table:turbine-coupling-vars}
\end{table}

\subsection{Blade heat-transfer model}
\label{sec:turbine}
\begin{figure}[ht!]
    \centering
    \begin{tikzpicture}[
        circ/.style={circle, draw, minimum size = 0.5cm, inner sep = 0pt, fill={rgb:black,1;white,15}, font=\bfseries},
    ]
        \draw (0, 0) node[inner sep=0] {\includegraphics[width=0.8\linewidth]{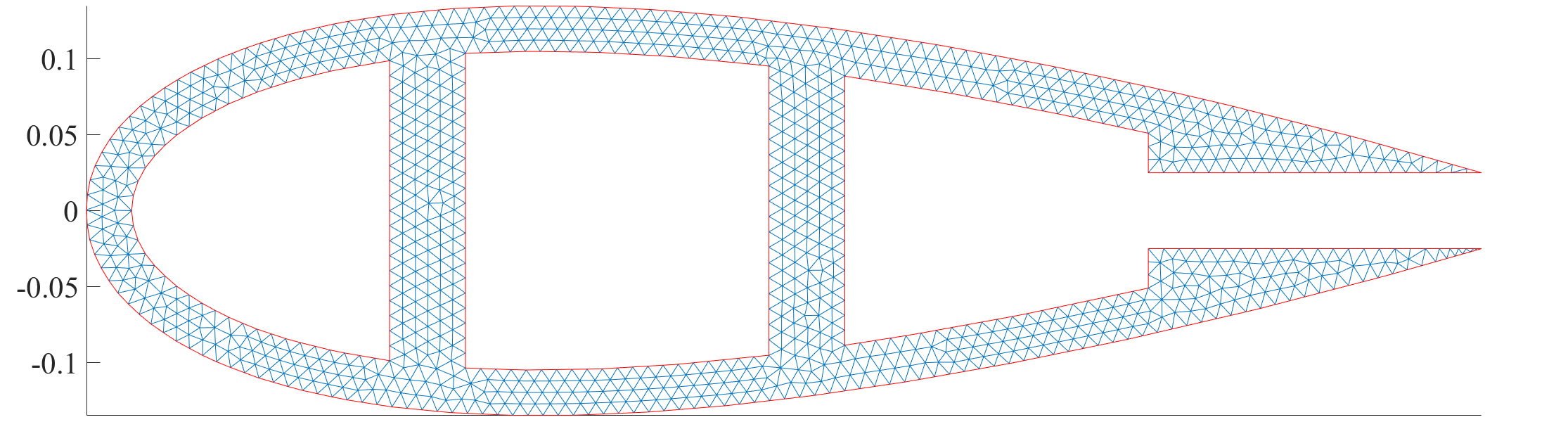}};
        
        \node at (-4.2, 0) [circ] (label1) {1};

        \node at (-1.5, 0) [circ] (label2) {2};

        \node at (1.8, 0) [circ] (label3) {3};

        \node at (-5.4, 1.5) [circ] (label4) {4};
    \end{tikzpicture}
    \hspace*{0.42cm}\includegraphics[width=0.82\linewidth]{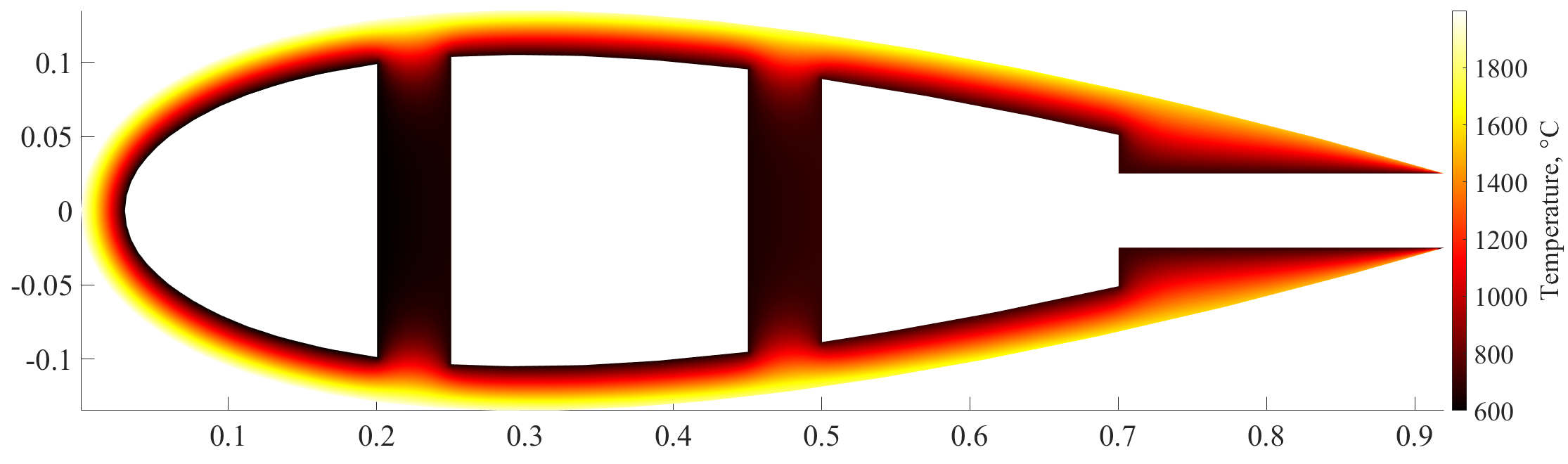}
    \caption{Coarse two-dimensional turbine blade mesh (top) and representative steady-state temperature distribution (bottom, in \(^{\circ}\)C). Numbered labels correspond to the boundaries on which Dirichlet boundary conditions are applied.}
    \label{fig:turbine_fem}
\end{figure}
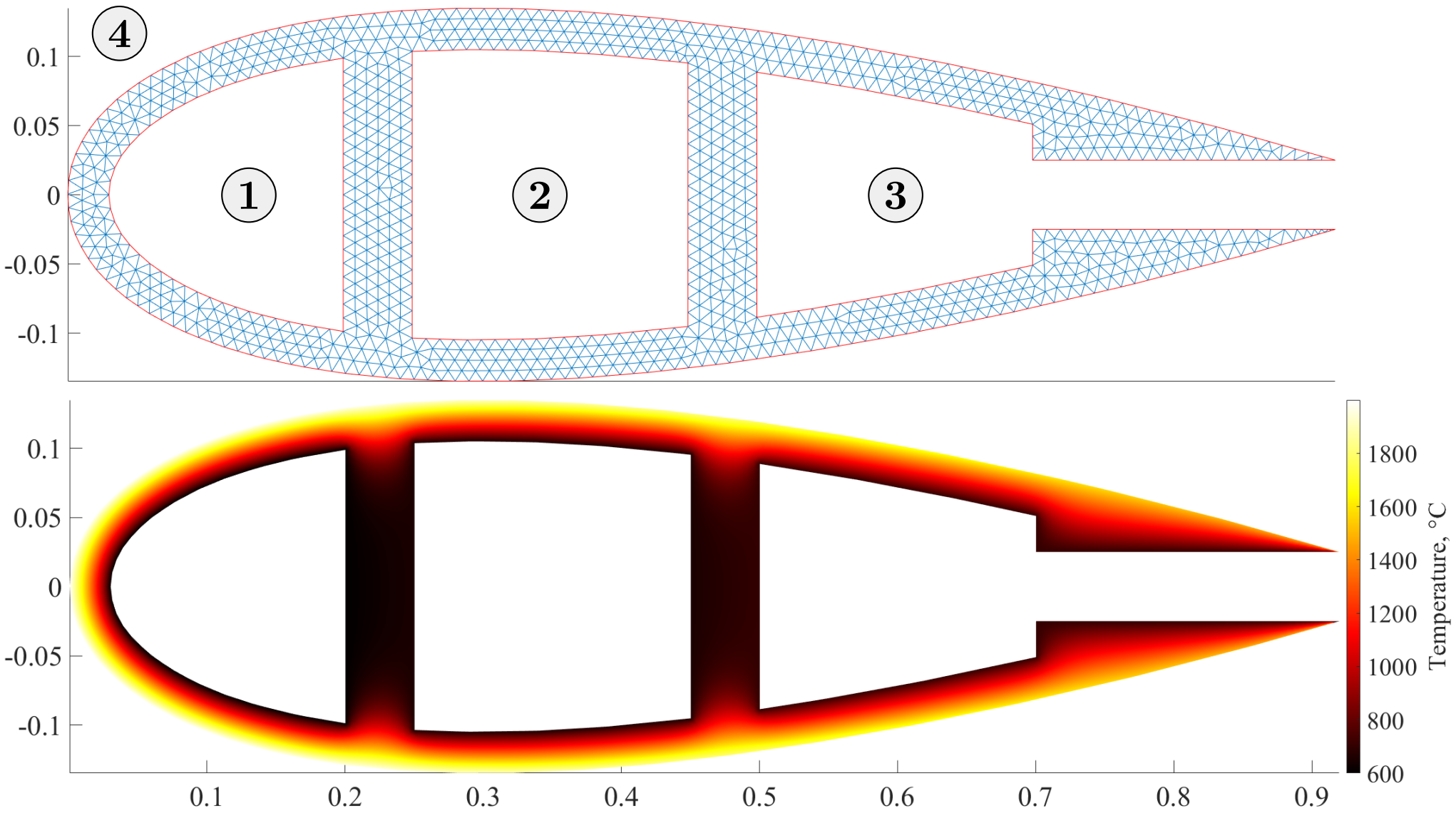

The heat-transfer discipline describes a turbine blade in a hot external flow with internal cooling channels. 
This is a simulation-based discipline: the bulk blade temperature \(T_{bulk}\) is obtained by solving the two-dimensional stationary heat equation using a finite element method implemented in MATLAB. With a slight abuse of notation, the equation is written as
\begin{equation*}
    k\nabla^2 h(\omega)=0,
    \qquad
    \omega \in\Omega .
\end{equation*}
The boundary conditions are
\begin{gather*}
    h(\omega)=T_{c_j},
    \qquad
    \omega \in \partial\Omega_j,\quad j=1,2,3, \\
    h(\omega)
    =
    h_{te}
    +
    (h_{le}-h_{te})
    \exp
    \left(
        -4
        \frac{(1\times 10^{-3})\omega_1^2}{4 \times 10^{-6}}
    \right),
    \qquad
    \omega \in\partial\Omega_4 .
\end{gather*}
Here, $\omega_1$ is the scalar spatial component of $\omega$ in the chordwise direction.
The coupling output \(f_1(x_1)\) is computed as the spatial average of the blade temperature field solution, and the coupling residual is 
\[
r_1(\x,\y) = y_1-f_1(x_1).
\]
The finite element mesh and a representative temperature field are shown in \Cref{fig:turbine_fem}. 

\subsection{Blade-lifetime model}
The blade-lifetime component predicts the expected blade time to failure. Its residual is
\begin{equation*}
    r_2(\x,\y)
    =
    \ln(y_2)
    -
    (P_{lm}/y_1-20 + (2\times10^{-14})y_3^2),
\end{equation*}
where \(P_{lm}\) is the Larson--Miller parameter for creep rupture. 
Here, we have applied a logarithmic transformation to the coupling variable to accommodate the large range of scales covered by $y_2$;
this transformation preserves the zero level set of the original residual, so the surrogate can be trained directly on the transformed residual observations.

\subsection{Turbine-performance model}
The turbine-performance component predicts the maximum engine power. Its residual is
\begin{equation*}
    r_3(\x,\y)
    =
    y_3
    -
    \left(
    F_{perf}
    (\dot{m}_0-N\dot{m})
    C_p T_0
    \left(
        1+T_g/T_0
        -
        2\sqrt{T_g/T_0}
    \right) + 100 y_2^2 + (10^{-4}) y_4^2
    \right),
\end{equation*}
where \(F_{perf}\), \(T_g\), and \(\dot{m}\) are design inputs, and the remaining quantities are constants.
Here, $N=90$ is the number of gas-turbine blades~\cite{jakeman2022adaptive}.
The associated coupling variable is \(y_3=P_{eng}\).

\subsection{Economics model}

The economics component predicts the turbine revenue. Its residual is
\begin{equation*}
r_4(\x,\y)=
    y_4 -
    F_{econ} (c_0/1000) y_2 y_3 ,
\end{equation*}
where \(c_0=0.07\) is a constant and \(F_{econ}\) is a design input. 

\subsection{Summary of residual equations}
In summary, the turbine residual equations are
\begin{align*}
r_1(\x,\y) & = y_1-f_1(x_1) \\
r_2(\x,\y)
& =
\ln(y_2)
-
(P_{lm}/y_1-20 + (2\times10^{-14})y_3^2) \\
r_3(\x,\y)
& =
y_3
-
\left(
F_{perf}
(\dot{m}_0-N\dot{m})
C_p T_0
\left(
    1+T_g/T_0
    -
    2\sqrt{T_g/T_0}
\right) + 100 y_2^2 + (10^{-4}) y_4^2
\right) \\
r_4(\x,\y)
& =
y_4 -
F_{econ} (c_0/1000) y_2 y_3
\end{align*}

\section{Constants used in numerical experiments}
\label{appendix:experiment-constants}

This appendix presents the design bounds, coupling bounds, and all constants for the example systems used in Section~\ref{section:numerical-experiments}.
Variable bounds are described using the notation
\[
\x \in
\begin{bmatrix}
\ell_1 & \ell_2 & \cdots & \ell_n \\
 u_1 & u_2 & \cdots & u_n
\end{bmatrix}^{T},
\]
where \(\ell_i\) and \(u_i\) denote the lower and upper bounds of the \(i\)-th component of \(\x\), respectively.

\subsection{Satellite}

The ten test inputs used in the satellite experiments described in Section~\ref{sec:satellite} are
\[ \mathbf{X} = \begin{bmatrix} (\mathbf{x}^{(1)})^T \\ (\mathbf{x}^{(2)})^T \\ \vdots \\ (\mathbf{x}^{(10)})^T 
\end{bmatrix} = \begin{bmatrix} 
0.2037 & 1.0992 & 0.3723 & 0.4781 & 0.6289 \\ 
1.4611 & 0.6413 & 0.9490 & 0.2057 & 1.7578 \\ 
1.7294 & 0.4224 & 0.5418 & 1.5018 & 1.0520 \\ 
0.4144 & 0.7223 & 1.7644 & 1.4525 & 0.2207 \\ 
0.8304 & 1.5306 & 1.5326 & 1.2222 & 0.5104 \\ 
1.0036 & 0.2898 & 0.7548 & 1.1595 & 1.2798 \\ 
0.8626 & 1.4120 & 1.2023 & 1.6525 & 0.8154 \\ 
1.4812 & 0.9708 & 1.0096 & 0.9861 & 1.5651 \\ 
0.5474 & 1.2750 & 1.3409 & 0.5238 & 1.3453 \\ 
1.2482 & 1.7407 & 0.2828 & 0.8253 & 0.9637
\end{bmatrix}. \]

\subsection{Aerostructures}

Additional constants that appear in the aerostructures disciplinary equations are listed in the following table.
\begin{table}[H]
\centering
\caption{Constants used in the aerostructures system.}
\begin{tabular}{rcl}
\hline
Constant & Value & Units\\
\hline
$C$ & 10 & $cm$ \\
$k_1$ & 4000 & $N/cm$ \\
$k_2$ & 4000 & $N/cm$ \\
$p$ & 0.1111 & $-$ \\
$q$ & 1 & $N/cm^2$ \\
$r$ & 0.9425 & $-$ \\
$z_1$ & 0.2 & $-$ \\
$z_2$ & 0.7 & $-$ \\
$\psi$ & 0.05 & $rad$ \\
$\theta_0$ & 0.26 & $rad$ \\
\hline
\end{tabular}
\end{table}

\subsection{Turbine}
The turbine system is adapted from \citet{jakeman2022adaptive} with additional feedback coupling terms. The design-variable bounds and additional constants used in the turbine example are listed in the following tables.
\begin{table}[ht!]
\centering
\label{table:aerostrux-constants}
\caption{Design-variable bounds for the turbine system.}
\begin{tabular}{rcl}
\hline
Variable & & Bounds \\
\hline
$\x_1$ & $\in$ &
$\begin{bmatrix}
590 & 640 & 690 & 29 & 1975 & 975 \\
610 & 660 & 710 & 31 & 2025 & 1025
\end{bmatrix}^{T}$ \\
$\x_2$ & $\in$ &
$\begin{bmatrix}
2.45 \times 10^{4} \\
2.55 \times 10^{4}
\end{bmatrix}^{T}$ \\
$\x_3$ & $\in$ &
$\begin{bmatrix}
0.108 & 1225 & 0.85 \\
0.132 & 1275 & 0.95
\end{bmatrix}^{T}$ \\
$\x_4$ & $\in$ &
$\begin{bmatrix}
0.9 \\
1.1
\end{bmatrix}^{T}$ \\
\hline
\end{tabular}
\end{table}

\begin{table}[H]
\centering
\caption{Constants used in the turbine system.}
\begin{tabular}{rcl}
\hline
Constant & Value & Units\\
\hline
$c_0$ & 0.07 & $-$ \\
$C_p$ & 1003.5 & $-$ \\
$N$ & 90 & $-$ \\
$\dot{m}_0$ & 30 & $kg/s$ \\
$T_0$ & 300 & $K$ \\
\hline
\end{tabular}
\end{table}

\clearpage

\end{document}